\documentclass[a4paper,fleqn]{cas-sc}

\usepackage[numbers,sort&compress,square]{natbib}

\usepackage{algorithm}
\usepackage{algpseudocode}
\usepackage{amsmath,amssymb,amsthm}
\usepackage{booktabs}
\usepackage{bbm}
\usepackage{graphicx}
\usepackage{subcaption}
\usepackage{float}
\usepackage{placeins}
\usepackage{bookmark}

\def\tsc#1{\csdef{#1}{\textsc{\lowercase{#1}}\xspace}}
\tsc{WGM}
\tsc{QE}

\DeclareMathOperator{\tr}{tr}

\DeclareMathOperator{\Var}{Var}

\newcommand{\bbC}{\mathbb{C}}
\newcommand{\bbOne}{\mathbbm{1}}

\newcommand{\calD}{\mathcal{D}}

\newcommand{\calI}{\mathcal{I}}
\newcommand{\calO}{\mathcal{O}}

\begin{document}

\shorttitle{CCC algorithm}    

\shortauthors{Chen et al.}

\title[mode=title]{A Corrected Composite Contour Trace Estimator for
Verifying Non-Hermitian Spectral Bounds}



%

\author[1]{Yuer Chen}
\ead{yechen20@fudan.edu.cn}

\author[2,3]{Kun Ding}
\cormark[1]
\ead{kunding@fudan.edu.cn}

\author[1,4]{Yingzhou Li}
\cormark[1]
\ead{yingzhouli@fudan.edu.cn}

\author[2,3]{Jing Lin}
\cormark[1]
\ead{jing_lin@fudan.edu.cn}

\affiliation[1]{organization={School of Mathematical Sciences,
            Fudan University},
            city={Shanghai},
            postcode={200433},
            country={China}}

\affiliation[2]{organization={Department of Physics,
            Fudan University},
            city={Shanghai},
            postcode={200438},
            country={China}}

\affiliation[3]{organization={State Key Laboratory of Surface Physics and
            Key Laboratory of Micro and Nano Photonic Structures
            (Ministry of Education), Fudan University},
            city={Shanghai},
            postcode={200438},
            country={China}}

\affiliation[4]{organization={Shanghai Key Laboratory for Contemporary
            Applied Mathematics, Fudan University},
            city={Shanghai},
            postcode={200433},
            country={China}}

\cortext[1]{Corresponding authors.}


\begin{abstract}
Spectral enclosures of non-Hermitian operators are important for
characterizing open systems, whose spectra can be sensitive to geometry
and boundary conditions. Direct computation of finite-system spectra
becomes costly for large, strongly nonnormal matrices. We develop a
framework for numerically testing candidate enclosures using rational
approximations of indicator functions and randomized trace estimation.
The analysis separates shifted-solve, sampling, and rational-approximation
errors, although the current implementation does not provide a complete
error certificate. We extend a composite trapezoidal construction for
circular contours to general regions, improving scalar accuracy over a
direct trapezoidal filter of comparable nominal degree. The corrected
composite contour trace estimator samples the approximate exterior count
and reduces sampling variance when the complementary matrix function has
smaller norm than the interior filter. Two-dimensional tests provide
evidence consistent with
candidate enclosures for matrices up to dimension $1{,}250{,}000$. In a
three-dimensional example, direct eigendecompositions identify
eigenvalues inside a predicted spectral hole at smaller sizes; trace
estimates extend to larger matrices, but their scaling remains unresolved.
\end{abstract}


\begin{highlights}
\item Trace tests separate rational, sampling, and linear-solver errors.
\item Composite contour filters sharpen accuracy with only inner-shift
factorizations.
\item Exterior-count trace sampling reduces variance when the filter is
near identity.
\item 2D tests reach $N=1{,}250{,}000$; 3D tests reliably detect in-gap eigenvalues in $177$ s.
\end{highlights}


\maketitle


\section{Introduction}\label{sec:intro}

\subsection{Physical and computational setting}\label{subsec:background}

Non-Hermitian operators arise naturally as effective descriptions of open
systems with gain, loss, dissipation, or non-reciprocal transport
\cite{NHP,NHSE,Okuma2023,Zhang2022ReviewNHSE}. Their eigenvalues are generally complex, and their left
and right eigenvectors need not be orthogonal. These features give rise to
phenomena without Hermitian counterparts and make the spectrum highly
sensitive to perturbations and boundary conditions.
In particular, the non-Hermitian skin effect manifests as the accumulation
of an extensive number of eigenstates near a boundary. Consequently, spectra under periodic boundary conditions (PBC) and open boundary conditions (OBC) can differ substantially even for asymptotically large systems, with the open-boundary spectrum potentially depending on the boundary geometry 
\cite{NHSE,Yao2018,Kunst2018,NHSE2,geoNHSE}.

This boundary sensitivity changes the role of bulk spectral predictions.
For a one-dimensional lattice, non-Bloch band theory uses a generalized
Brillouin zone to describe the open-boundary spectrum \cite{Yao2018,Yang2020,nonbloch}.
In two and higher dimensions, by contrast, no comparably general framework exists for arbitrary boundary geometries. Approaches based on periodic-boundary spectra  \cite{Fishbound}, non-Bloch constructions \cite{Hu2025}, or Amoeba formulations \cite{Amoeba} can provide candidate spectral regions or bounds from bulk properties, and thus, their validity for a given open-boundary geometry requires examination. The breakdown of conventional bulk-boundary correspondence and the possible collapse of OBC spectra further complicate such predictions \cite{Fishbound,Amoeba,Hu2025}. Consequently, establishing the spectral behavior of large higher-dimensional systems often still requires direct computation, which becomes increasingly challenging as the system size grows.

Let $\Omega$ denote a spatial domain and let
$H_{\Omega,N}\in\bbC^{N\times N}$ be the sparse non-Hermitian matrix
obtained from an $N$-site discretization. Its off-diagonal entries encode
hopping between lattice sites, while its diagonal entries may include
complex on-site potentials. The system is called \emph{reciprocal} if
$H_{\Omega,N}(i,j)=H_{\Omega,N}(j,i)$ for all $i$ and $j$, and
\emph{non-reciprocal} otherwise. Here reciprocity means transpose symmetry,
$H_{\Omega,N}=H_{\Omega,N}^{\top}$, rather than Hermitian symmetry. Thus,
complex diagonal terms or complex reciprocal hopping amplitudes may make
$H_{\Omega,N}$ non-Hermitian.

The underlying physical problem concerns a family of domains obtained by
admissible boundary perturbations that preserve the bulk connectivity. One
seeks a bounded open region $\calD\subset\bbC$ such that
\begin{equation}\label{eq:spectral_bound}
    \Lambda(H_{\widetilde\Omega,N})
    \subset\overline{\calD}
    \quad\text{for all admissible }\widetilde\Omega
    \text{ and sufficiently large }N,
\end{equation}
where $\Lambda(\cdot)$ denotes the spectrum. General results for such
structured nonnormal matrix families remain limited
\cite{GNANG202072,NOSCHESE201957,Pseudospectra}. The computational task in
this paper is a finite-dimensional prerequisite for this asymptotic
question: for a fixed domain $\Omega$ and increasing $N$, we test whether
a prescribed region $\overline{\calD}$ contains every eigenvalue of
$H_{\Omega,N}$. We henceforth abbreviate $H_{\Omega,N}$ as $H_N$.

\subsection{Computational challenges and existing approaches}
\label{subsec:existing_eigensolvers}

\begin{figure}[pos=H]
\centering
\begin{subfigure}[b]{0.29\textwidth}
    \centering
    \includegraphics[height=84pt]{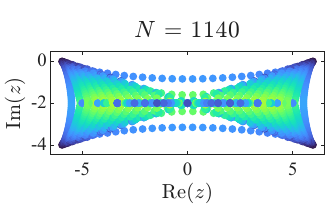}
    \caption{$N=1140$, \texttt{eig} time: $1.874$ s.}
    \label{fig:OBCNx30cond}
\end{subfigure}
\hspace{0.008\textwidth}
\begin{subfigure}[b]{0.29\textwidth}
    \centering
    \includegraphics[height=84pt]{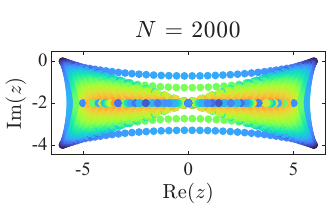}
    \caption{$N=2000$, \texttt{eig} time: $9.974$ s.}
    \label{fig:OBCNx40cond}
\end{subfigure}
\hspace{0.008\textwidth}
\begin{subfigure}[b]{0.367\textwidth}
    \centering
    \includegraphics[height=84pt]{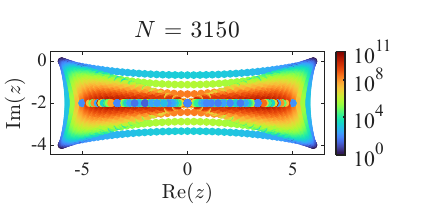}
    \caption{$N=3150$, \texttt{eig} time: $54.788$ s.}
    \label{fig:OBCNx50cond}
\end{subfigure}
\caption{Reciprocal system: eigenvector condition numbers
$\kappa(\lambda_i)=1/|y_i^*x_i|$, shown on a common logarithmic color scale.
The same scale is used in all three panels; the colorbar appears only in the
rightmost panel. Their rapid growth with the matrix dimension illustrates
the increasing forward sensitivity of the nonnormal eigenproblem.}
\label{fig:cond_numbers}
\end{figure}

The direct approach computes the complete spectrum and then checks the
enclosure. Dense QR-based eigensolvers require $\mathcal{O}(N^3)$ work and
lose the sparsity of $H_N$ during reduction. Nonnormality creates an
additional obstacle: both eigenvalues and resolvents can be highly
sensitive to perturbations and roundoff errors. For some particularly
difficult instances of the reciprocal system studied below, MATLAB's
\texttt{eig} does not converge in double precision around $N=10^4$ after
more than one day, although a random matrix of the same dimension is
processed in approximately one minute.
Figure~\ref{fig:cond_numbers} illustrates the rapid growth of the
eigenvector condition numbers in smaller instances.

Higher precision can mitigate forward sensitivity, but it does not remove
the cubic complexity. Sparse projection methods, including
Arnoldi/Krylov--Schur and Davidson-type algorithms, are effective when only
a selected part of the spectrum is required
\cite{HarmonicRR,SaadItereig,krylovschur}. They do not by themselves prove
that no eigenvalue has been missed outside an irregular candidate region;
doing so requires a sufficiently complete search over its complement or
boundary. Contour-integral eigensolvers such as FEAST and Sakurai--Sugiura
methods target all eigenvalues in a prescribed subregion
\cite{ComplexCompositeZolo,dualFEAST,RealCompositeZolo,SAKURAI,HFEAST}.
Applying these methods directly to the present enclosure problem, however,
would require resolving a count close to $N$ or covering
the relevant exterior by many subregions, together with subspace-size and
completeness checks. These requirements become costly for the large,
strongly nonnormal matrices considered here.

Green's-function tests offer a physically motivated alternative. They
probe entries of $(H_N-\sigma I)^{-1}$ and infer whether the sampling point
$\sigma$ lies inside or outside the limiting spectral region
\cite{Fishbound}. A high-resolution two-dimensional test nevertheless
requires shifted solves over a dense grid of $\sigma$ values. Sampling a
unit square with spacing $0.01$, for example, already entails $10^4$
linear-system solves. Existing numerical studies have therefore generally
been restricted to matrices of order $10^3$--$10^4$
\cite{squarebound,Fishbound}. These limitations motivate an
eigenvalue-counting formulation that tests a proposed enclosure for a
large finite matrix without resolving every eigenvalue.

\subsection{Trace reformulation and algorithmic motivation}
\label{subsec:existing_estimators}

Let $\calD\subset\bbC$ be a bounded open region with
$\Lambda(H_N)\cap\partial\calD=\varnothing$. For
$z\notin\partial\calD$, define
\begin{equation*}
    \bbOne_{\calD}(z)
    =\begin{cases}
        1, & z\in\calD, \\
        0, & z\in\bbC\setminus\overline{\calD}.
    \end{cases}
\end{equation*}
Counting algebraic multiplicities, the enclosure condition is equivalent
to
\begin{equation}\label{eq:trace_equivalence}
    \tr\!\left(\bbOne_{\calD}(H_N)\right)=N.
\end{equation}
This identity turns spectral-bound testing into an eigenvalue-counting
problem. A contour integral represents the indicator, and its quadrature
discretization yields a rational filter $r$. Write $R:=r(H_N)$ for its
matrix evaluation. Applying $R$ to a vector requires only shifted sparse
solves, without forming the generally dense spectral projector. Randomized
trace estimation then approximates $\tr(R)$ from a small number of such
matrix-vector products. Related estimators have been used for traces and
log-determinants of matrix
functions, spectral densities, and eigenvalue counts
\cite{avron2011randomized,DiNapoli2016,Lin2017,Saibaba2017}.

Three accuracy obstacles must be addressed simultaneously. First, every
filter application inherits errors from the shifted linear systems. Second,
the scalar rational-approximation error accumulates over all $N$
eigenvalues, so a fixed-degree filter can lose accuracy as the matrix grows.
Third, direct randomized estimation samples an approximate interior
projector $R\approx I_N$. Its Frobenius norm generally grows with $N$,
and the resulting sampling error can be much larger than the unit accuracy
needed to distinguish an exact count of $N$ from $N-1$.
For illustration, if $R=I_N$, the uncorrected real-part estimator has
standard deviation $\sqrt{N/p}$: at $N=1{,}250{,}000$ and $p=10$, this is
about $354$. This is not a measured deviation for the nonnormal filter
$R$; its real-part variance depends on the Hermitian part of $R$.

The proposed corrected composite contour (CCC) trace estimator addresses
the latter two obstacles separately.
A composite contour construction first maps the inner and outer target sets
to opposite sides of the unit circle and then sharpens their separation by
a second rational filter. This increases the effective scalar degree while
requiring sparse factorizations only for the inner contour shifts. For the
trace calculation, we use the identity
\begin{equation*}
    \tr(r(H_N))=N-\tr(I_N-r(H_N))
\end{equation*}
and sample the approximate exterior projector. When the proposed enclosure
is valid and $I_N-r(H_N)$ has small norm, the correction reduces the
variance relative to sampling $r(H_N)$ directly. The analysis in
Section~\ref{sec:error_decomposition} quantifies the rational, sampling,
and solver contributions and identifies diagnostics for each. It does not
yet provide a fully computable total-error certificate, so the large-scale
results below are interpreted as numerical evidence under the stated
buffer-zone convention.

\subsection{Contributions}\label{subsec:contributions}

The main contributions of this work are summarized as follows.
\begin{itemize}
    \item We formulate numerical tests of candidate non-Hermitian spectral
    enclosures as an indicator-function trace problem. The error framework
    separates rational-approximation, randomized sampling, and shifted
    linear-system errors.
    \item We generalize the composite contour construction from circular
    contours to simply or multiply connected regions with piecewise smooth
    boundaries. The outer degree improves the approximation without a
    proportional increase in sparse matrix factorizations because the outer
    shifted systems share a Krylov basis.
    \item We introduce the CCC trace estimator. It estimates the exterior
    count and reduces the sampling variance when the proposed region is
    valid and the approximate exterior projector
    has smaller norm than its interior counterpart.
    \item Numerical experiments show near-machine-precision composite
    filtering and evidence consistent with two-dimensional spectral
    enclosures through $N=1{,}250{,}000$.
    \item In three dimensions, direct eigendecompositions confirm
    eigenvalues inside a predicted spectral hole at smaller sizes; trace
    estimates reach $N=65{,}536$, without establishing a scaling law.
\end{itemize}

\subsection{Organization of the article}\label{subsec:organization}

Section~\ref{sec:composite} develops the contour-based rational
approximation and its composite extension to general regions.
Section~\ref{sec:ccc} presents the CCC estimator, its implementation with
multi-shift GMRES, and the error decomposition and diagnostics.
Section~\ref{sec:numerical} reports the approximation tests and the
reciprocal, non-reciprocal, and three-dimensional experiments.
Section~\ref{sec:conclusion} concludes the paper.

\section{Composite contour and rational-function
approximation}\label{sec:composite}

This section develops the rational approximation used to evaluate spectral
indicators without explicitly computing the eigenvalues of $H_N$. We first
discretize the contour-integral representation of the indicator function
on a contour, obtaining a rational function evaluated through
shifted linear systems. We then introduce a composite construction that
sharpens this approximation by mapping the interior and exterior regions
to opposite sides of the unit circle and applying a second low-degree
contour filter. This construction provides the deterministic approximation
component of the CCC estimator introduced in Section~\ref{sec:ccc}.

\subsection{Rational approximation of the indicator
function}\label{subsec:rational_approx}

Let $\calD\subset\bbC$ be a bounded open region whose boundary is a
finite union of nonintersecting, piecewise smooth Jordan curves. We orient
the outer
boundary counterclockwise and every inner boundary clockwise. For any
$z\notin\partial\calD$, the winding-number formula gives
\begin{equation}\label{eq:indicator_contour}
    \bbOne_{\calD}(z)
    = \frac{1}{2\pi\imath}\int_{\partial\calD}
    \frac{1}{\zeta-z}\,d\zeta,
\end{equation}
where the value is one for $z\in\calD$ and zero in the complementary
components $z\not\in\calD$. This representation applies to both simply and
multiply connected regions.

Because $\bbOne_{\calD}$ is discontinuous on $\partial\calD$, a uniform
rational approximation requires the sets on which the target values are
zero and one to be separated from the contour. Given a buffer radius $r>0$,
we use $\calD(s)$ to denote the signed offset of $\calD$ by distance $s$:
$s>0$ expands the region outward, whereas $s<0$ contracts it inward. We
regard each $\calD(s)$ as an open region and assume that $|s|\leq r$ is
sufficiently small that $\partial\calD(s)$ consists of nonintersecting,
piecewise smooth curves with the same connectivity as $\partial\calD$. For
a smooth boundary component with a
parametrization $\gamma(t)$ and outward unit normal $\hat{\mathbf n}(t)$,
the signed offset is locally represented by
\begin{equation}\label{eq:offset_curve}
    \gamma^{(s)}(t)
    = \gamma(t)+s\hat{\mathbf n}(t).
\end{equation}
For piecewise smooth boundaries, the shifted segments are joined at the
corners to form a closed offset curve. The outward normal on an inner
boundary points into the corresponding hole.

We define the separated approximation sets by
\begin{equation}\label{eq:approximation_sets}
    \calI=\overline{\calD(-r)},
    \qquad\text{and}\qquad
    \calO=\bbC\setminus\calD(r).
\end{equation}
The filter is constructed to approximate one on $\calI$ and zero on
$\calO$. The annular region
$\calD(r)\setminus\overline{\calD(-r)}$ contains the contour and forms
the buffer zone, whose total thickness across the contour is $2r$. No
approximation guarantee is imposed on this zone. The radius $r$ determines
only the target sets on which the filter error is assessed; it does not
change the contour, quadrature poles, or rational filter itself.

The integration contour and all quadrature poles are placed directly on
$\partial\calD$. Let $\gamma:[0,1]\to\bbC$ be a periodic, positively
oriented parametrization of a smooth contour component, and let
\begin{equation*}
    t_j=\frac{j-1/2}{k},
    \qquad j=1,\ldots,k,
\end{equation*}
be the midpoint trapezoidal nodes. The corresponding poles and weights are
\begin{equation}\label{eq:trapezoidal_poles_weights}
    p_j^{(k)}=\gamma(t_j),
    \qquad\text{and}\qquad
    w_j^{(k)}=\frac{\gamma'(t_j)}{2\pi\imath k}.
\end{equation}
Here, $\gamma'(t)$ denotes the derivative of the contour parametrization
with respect to $t$. For a piecewise smooth or multiply connected boundary,
a similar rule is applied to each smooth segment and boundary component,
with weights carrying the prescribed orientation. Hereafter, $k$ denotes
the total number of
quadrature poles over all components.

The superscript $(\mathrm{T})$ denotes direct trapezoidal discretization.
Discretizing \eqref{eq:indicator_contour} gives the trapezoidal contour
filter
\begin{equation}\label{eq:trapezoidal_filter}
    r_{\partial\calD,k}^{(\mathrm{T})}(z)
    =\sum_{j=1}^{k}\frac{w_j^{(k)}}{p_j^{(k)}-z}.
\end{equation}
It is useful to distinguish its interior and exterior scalar errors,
\begin{equation}\label{eq:scalar_filter_errors}
    \varepsilon_{\mathrm{in}}^{(k)}
    =\sup_{z\in\calI}
    \left|1-r_{\partial\calD,k}^{(\mathrm{T})}(z)\right|,
    \qquad\text{and}\qquad
    \varepsilon_{\mathrm{out}}^{(k)}
    =\sup_{z\in\calO}
    \left|r_{\partial\calD,k}^{(\mathrm{T})}(z)\right|.
\end{equation}
These quantities measure how well the filter separates the prescribed
inner and outer sets; they do not control its behavior in the buffer zone.

We use the same symbol for a scalar rational function and its evaluation at
a matrix. The associated matrix function is
\begin{equation}\label{eq:trapezoidal_matrix_filter}
    r_{\partial\calD,k}^{(\mathrm{T})}(H_N)
    =\sum_{j=1}^{k}w_j^{(k)}
    (p_j^{(k)}I-H_N)^{-1}.
\end{equation}
This representation is central computationally because applying the filter
requires only shifted linear-system solves and does not require forming a
dense spectral projector. If no pole intersects $\Lambda(H_N)$, then
\begin{equation}\label{eq:trace_filter_eigenvalues}
    \tr\!\left(r_{\partial\calD,k}^{(\mathrm{T})}(H_N)\right)
    =\sum_{j=1}^{N}
    r_{\partial\calD,k}^{(\mathrm{T})}(\lambda_j),
\end{equation}
where $\lambda_1,\ldots,\lambda_N$ are the eigenvalues of $H_N$, counted
with algebraic multiplicity. We define the signed rational-approximation
error of the direct filter in the interior count by
\begin{equation}\label{eq:rational_count_error}
    E_{k,\mathrm{in}}^{\mathrm{rat}}(H_N,\calD)
    =\tr\!\left(r_{\partial\calD,k}^{(\mathrm{T})}(H_N)\right)
    -\tr\!\left(\bbOne_{\calD}(H_N)\right).
\end{equation}
If $\Lambda(H_N)\subset\calI\cup\calO$, let
\begin{equation*}
    n_{\mathrm{in}}=\#\{\lambda_j\in\calI\},
    \qquad\text{and}\qquad
    n_{\mathrm{out}}=\#\{\lambda_j\in\calO\}.
\end{equation*}
Then the scalar filter errors give the bound
\begin{equation}\label{eq:rational_count_error_bound}
    \left|E_{k,\mathrm{in}}^{\mathrm{rat}}(H_N,\calD)\right|
    \leq n_{\mathrm{in}}\varepsilon_{\mathrm{in}}^{(k)}
    +n_{\mathrm{out}}\varepsilon_{\mathrm{out}}^{(k)}
    \leq N\max\left\{\varepsilon_{\mathrm{in}}^{(k)},
    \varepsilon_{\mathrm{out}}^{(k)}\right\}.
\end{equation}
This bound does not apply to the case that there exist eigenvalues in the
buffer zone.

Using rational matrix functions to approximate spectral projectors is a
classical technique in the computation of selected
eigenpairs~\cite{FEASTorigin,SAKURAI}. For a nonnormal matrix, however,
small scalar errors on the spectrum do not by themselves imply a small
matrix-function error in norm; the latter can also depend on eigenvector
conditioning or resolvent growth. This distinction is important because the
counting error \eqref{eq:rational_count_error} is determined by the filter
values at the eigenvalues, whereas the sampling error studied in
Section~\ref{sec:ccc} depends on matrix norms.

\subsection{Composite rule for general regions}\label{subsec:composite_rule}

The composite rule for the unit circle factors a high-degree trapezoidal
filter into two low-degree filters connected by a M\"obius
transformation \cite{ComplexCompositeZolo}. We extend this construction to
simply or multiply connected regions with piecewise smooth boundaries.
For sufficiently large $k_1$, the inner filter
$r_{\partial\calD,k_1}^{(\mathrm{T})}$ maps $\calI$ and $\calO$ to the
right and left half-planes separated by $\{\mathrm{Re}(z)=1/2\}$,
respectively. The M\"obius transformation $T(z)=(1-z)/z$ then maps these
half-planes to the interior and exterior of the unit circle. For an even
outer degree $k_2$, composing with a $k_2$-point trapezoidal filter on
that circle yields
\begin{equation}\label{eq:composite_rule}
r_{k_1,k_2}(z)=
r_{\{|z|=1\},k_2}^{(\mathrm{T})}
\big(T(r_{\partial\calD,k_1}^{(\mathrm{T})}(z))\big)
=\sum_{i=1}^{k_2} c_i^{(k_2)}
\big(r_{\partial\calD,k_1}^{(\mathrm{T})}(z)
-s_i^{(k_2)}\big)^{-1}
r_{\partial\calD,k_1}^{(\mathrm{T})}(z),
\end{equation}
where $c_i^{(k_2)} = \sigma_i^{(k_2)}/\big(k_2(1+\sigma_i^{(k_2)})\big)$
and $s_i^{(k_2)} = 1/(1+\sigma_i^{(k_2)})$. Here,
$\{\sigma_i^{(k_2)}\}$ are the $k_2$ solutions of
$\sigma^{k_2}=-1$, namely
\[
    \sigma_i^{(k_2)}
    =\exp\!\left(\frac{(2i-1)\pi\imath}{k_2}\right),
    \qquad i=1,\ldots,k_2.
\]

The function $r_{k_1,k_2}$ is obtained by composition and therefore carries
no $(\mathrm{T})$ superscript. Moreover, it is not a direct quadrature
discretization on $\partial\calD$. We consequently omit $\partial\calD$
from the subscript of the composite function.

The construction is numerically attractive because the outer rational
function acts on sets separated by the unit circle and sharpens the inner
approximation rapidly. Numerical evidence for its advantages over direct
trapezoidal
discretization is presented in Section~\ref{subsec:composite_comparison}.
The optimality results
available for the circular construction, however, concern only this outer
rational function. They do not establish optimality of the full composite
function $r_{k_1,k_2}$ for a general region. A corresponding theory for
the complete composition, including the interaction between its two
degrees, is left for future work.

The present construction also constrains the choice of $k_1$. The inner
degree must be sufficiently large that
$r_{\partial\calD,k_1}^{(\mathrm{T})}(\calI)$ and
$r_{\partial\calD,k_1}^{(\mathrm{T})}(\calO)$ are separated by a line near
$\mathrm{Re}(z)=1/2$ before the M\"{o}bius transformation is applied.
Thus, $k_1$ and $k_2$ cannot yet be selected independently. If a composite
construction could be designed whose final poles remain on
$\partial\calD$, then, analogously to the circular
case~\cite{ComplexCompositeZolo}, the inner and outer degrees could be
chosen freely. Developing such a construction is another important
direction for future work.

\section{Corrected composite contour trace estimator}\label{sec:ccc}

We distinguish the filter construction from the sampling strategy. The
filter may be direct or composite, while the trace estimate may be
uncorrected or corrected. The correction samples the complementary operator
and recovers the interior count by subtracting its trace estimate from
$N$. Here, MS denotes modified sampling and CR denotes the composite
rule. The four combinations are
\begin{center}
\begin{tabular}{lll}
    \toprule
    Method & Filter & Trace sampling \\
    \midrule
    R & Direct trapezoidal & Uncorrected \\
    CR & Composite & Uncorrected \\
    MS-R & Direct trapezoidal & Corrected \\
    MS-CR(CCC) & Composite & Corrected \\
    \bottomrule
\end{tabular}
\end{center}
Algorithm~\ref{alg:direct_trace} describes the R method (uncorrected
direct filtering), whereas Algorithm~\ref{alg:composite_trace}
describes the MS-CR(CCC) method (composite filtering with corrected
sampling).

\subsection{Direct contour trace estimator}
\label{subsec:randomized_trace}

The direct contour trace estimator combines the standard trapezoidal
contour approximation from Section~\ref{subsec:rational_approx} with
randomized trace estimation. In particular, it uses the scalar rational
filter $r_{\partial\calD,k}^{(\mathrm{T})}(z)$ defined in
\eqref{eq:trapezoidal_filter} and its matrix-function form
$r_{\partial\calD,k}^{(\mathrm{T})}(H_N)$ in
\eqref{eq:trapezoidal_matrix_filter}. Rather than explicitly forming this
generally dense matrix, for each standard complex Gaussian random vector
$v$ we compute the matrix-vector product
$r_{\partial\calD,k}^{(\mathrm{T})}(H_N)v$ and the scalar sample
$v^{*}r_{\partial\calD,k}^{(\mathrm{T})}(H_N)v$. Averaging these scalar
samples provides an estimator of
$\tr(r_{\partial\calD,k}^{(\mathrm{T})}(H_N))$~\cite{tropp2020}. By
\eqref{eq:trace_filter_eigenvalues} and \eqref{eq:rational_count_error},
this filtered trace approximates the number of eigenvalues of $H_N$ in
$\calD$, counted with algebraic multiplicity.

We first recall the randomized trace estimator for a general matrix $A$.
Let $v$ be a complex Gaussian random vector given by
\begin{equation*}
    v = \frac{\sqrt{2}}{2} (x + \imath y), \quad x, y \sim \mathcal{N}(0_N,
    I_N),
\end{equation*}
denoted $v \sim \mathcal{CN}(0_N, I_N)$. It satisfies
\begin{equation}\label{eq:gaussian_moments}
    \mathbb{E}[vv^{*}] = I_N,
    \qquad\text{and}\qquad
    \mathbb{E}[vv^{\top}] = O_N,
\end{equation}
where $O_N$ denotes the $N\times N$ zero matrix. For any
$A\in\mathbb{C}^{N\times N}$, the moment identity in
\eqref{eq:gaussian_moments} gives
\begin{equation*}
    \mathbb{E}[v^{*}Av]
    =\mathbb{E}[\tr(Avv^{*})]
    =\tr\!\left(A\mathbb{E}[vv^{*}]\right)
    =\tr(A).
\end{equation*}
Hence, $\xi=v^{*}Av$ is an unbiased estimator of $\tr(A)$. Using $p$
independent samples $V = (v_1, \ldots, v_p) \in \mathbb{C}^{N \times p}$
gives
\begin{equation}\label{eq:random_trace_estimator}
    \xi_p = \frac{1}{p} \sum_{i=1}^{p} v_i^{*} A v_i = \frac{1}{p} \tr(V^{*}
    A V) \approx \tr(A).
\end{equation}
Because the vectors $v_i$ are independent and identically distributed,
additivity of the complex variance defined in
Section~\ref{subsec:sampling_error} gives
\begin{equation*}
    \Var_{\mathbb{C}}(\xi_p)
    =\frac{1}{p^2}\sum_{i=1}^{p}
    \Var_{\mathbb{C}}(v_i^{*}Av_i)
    =\frac{1}{p}\Var_{\mathbb{C}}(\xi).
\end{equation*}
Thus, averaging $p$ samples reduces the variance by a factor of $p$
relative to a single sample. Applying
$r_{\partial\calD,k}^{(\mathrm{T})}(H_N)$ to $V$ reduces to solving the
shifted systems $(p_i I-H_N)X=V$, $i=1,\ldots,k$. These systems have the
same sparsity pattern as $H_N$, so sparse direct solvers can exploit the
underlying sparse structure to reduce the computational cost
\cite{multifrontal,nesteddissection,LiYing2017DHIF}. Under the standard
nested-dissection estimates, a two-dimensional five-point discretization
requires $\mathcal{O}(N^{3/2})$ work per factorization and
$\mathcal{O}(N\log N)$ work per right-hand-side solve. The corresponding
costs for a three-dimensional seven-point discretization are
$\mathcal{O}(N^2)$ and $\mathcal{O}(N^{4/3})$, respectively. Hence, for
$k$ shifts and $p$ probe vectors, the direct estimator has the typical
complexity
\begin{equation*}
    \mathcal{O}(kN^{3/2}+kpN\log N)
    \qquad\text{in two dimensions},
\end{equation*}
and
\begin{equation*}
    \mathcal{O}(kN^2+kpN^{4/3})
    \qquad\text{in three dimensions}.
\end{equation*}

\begin{algorithm}[hbt]
\caption{Direct trace estimator for testing a candidate spectral
enclosure}\label{alg:direct_trace}
\begin{algorithmic}[1]
\Require Region $\calD$, rational degree $k$, number of Gaussian vectors
$p$, matrix $H_N$
\Ensure Filtered eigenvalue-count estimate $\mathrm{Re}(\xi_p)$
\State Compute poles and weights $\{p_i^{(k)}, w_i^{(k)}\}_{i=1}^{k}$ of
$r_{\partial\calD,k}^{(\mathrm{T})}(z)$
\For{$i = 1, \ldots, k$}
    \State Precompute factorization of $p_i^{(k)} I - H_N$ (e.g., $LU$ or
    sparse direct)
\EndFor
\State Define operator $G(V) = \sum_{i=1}^{k} w_i^{(k)} (p_i^{(k)} I -
H_N)^{-1} V$
\State Generate Gaussian random matrix $V \in \mathbb{C}^{N \times p}$
\State Compute $G(V)$
\State \Return $\mathrm{Re}(\xi_p) = \mathrm{Re}(\tr(V^{*} G(V))) / p$
\end{algorithmic}
\end{algorithm}

Algorithm~\ref{alg:direct_trace} summarizes the resulting direct contour
trace estimator. The exact count $\tr(\bbOne_{\calD}(H_N))$ is a real
integer, whereas its filtered stochastic approximation may contain a small
imaginary component because the contour quadrature, random sampling, and
shifted solves use complex arithmetic. Since this imaginary component does
not contribute to the eigenvalue count, the algorithm returns
$\mathrm{Re}(\xi_p)$ as the filtered count estimate.

\subsection{The CCC algorithm}\label{subsec:ccc_algorithm}

The CCC algorithm combines the composite rational approximation from
Section~\ref{subsec:composite_rule} with a corrected randomized trace
estimator. We first describe the complete procedure and then summarize it in
Algorithm~\ref{alg:composite_trace}.

For brevity, we denote the trapezoidal matrix filter in
\eqref{eq:trapezoidal_matrix_filter} with $k=k_1$ by
\begin{equation*}
    \mathcal{G}
    :=r_{\partial\calD,k_1}^{(\mathrm{T})}(H_N)
    =\sum_{i=1}^{k_1}w_i^{(k_1)}
    (p_i^{(k_1)}I_N-H_N)^{-1}.
\end{equation*}
This is the inner contour-filter operator; its action on a block is
$\mathcal{G}X=G(X)$ in Algorithm~\ref{alg:direct_trace} with $k=k_1$.
The $k_1$ shifted matrices are factorized once, after which each application
of $\mathcal{G}$ uses triangular solves with the stored factors.
For a Gaussian probe matrix $V\in\mathbb{C}^{N\times p}$, we first compute
\begin{equation*}
    Y=\mathcal{G}V.
\end{equation*}
The matrix-function form of \eqref{eq:composite_rule} then gives
\begin{equation}\label{eq:composite_matrix_action}
    r_{k_1,k_2}(H_N)V
    =\sum_{j=1}^{k_2}c_j^{(k_2)}U_j,
    \qquad\text{where}\qquad
    (\mathcal{G}-s_j^{(k_2)}I_N)U_j=Y.
\end{equation}
For the composite matrix function to be well defined, each outer pole
$s_j^{(k_2)}$ must lie outside $\Lambda(\mathcal{G})$, so that
$\mathcal{G}-s_j^{(k_2)}I_N$ is nonsingular. In practice, the poles should
also be sufficiently separated from the pseudospectrum of $\mathcal{G}$ to
avoid large resolvent norms and to obtain stable and efficient iterative
solves.

The shifted systems in \eqref{eq:composite_matrix_action} share the Krylov
subspace $\mathcal{K}_m(\mathcal{G},Y)$ and are therefore solved
simultaneously by multi-shift GMRES~\cite{multishiftGMRES}. Each Krylov
iteration applies $\mathcal{G}$ through the $k_1$ precomputed shifted
factorizations. The composite representation therefore requires direct
factorizations only for the $k_1$ inner shifts of $H_N$; the $k_2$ outer
systems are instead treated iteratively as shifts of the common operator
$\mathcal{G}$. Multi-shift GMRES further reduces their cost by reusing one
Krylov basis for all outer shifts. We denote the resulting block by
\begin{equation*}
    W:=(w_1,\ldots,w_p)=r_{k_1,k_2}(H_N)V.
\end{equation*}

The correction follows from the trace identity
\begin{equation}\label{eq:corrected_trace_identity}
    \tr(r_{k_1,k_2}(H_N))
    =N-\tr(I_N-r_{k_1,k_2}(H_N)).
\end{equation}
Instead of directly sampling the approximate interior projector, we sample
the complementary operator. Define the complex-valued trace estimator
\begin{equation}\label{eq:corrected_count_estimators}
    \widehat\xi_{\mathrm{out}}
    :=\frac{1}{p}\tr\!\left(V^{*}(V-W)\right),
    \qquad\text{and}\qquad
    \widehat n_{\mathrm{out}}:=\mathrm{Re}(\widehat\xi_{\mathrm{out}}),
    \qquad\text{and}\qquad
    \widehat n_{\mathrm{in}}:=N-\widehat n_{\mathrm{out}}.
\end{equation}
Algorithm~\ref{alg:composite_trace} summarizes this implementation.

\begin{algorithm}[H]
\caption{Corrected composite contour trace estimator for testing a
candidate spectral enclosure}\label{alg:composite_trace}
\begin{algorithmic}[1]
\Require Region $\calD$, inner degree $k_1$, outer degree $k_2$, number of
Gaussian vectors $p$, GMRES tolerance $\tau$, matrix $H_N$
\Ensure Filtered counts $\widehat n_{\mathrm{out}}$ and
$\widehat n_{\mathrm{in}}$
\State Compute poles and weights $\{p_i^{(k_1)}, w_i^{(k_1)}\}$ of
$r_{\partial\calD,k_1}^{(\mathrm{T})}(z)$
\State Compute outer shifts and coefficients
$\{s_j^{(k_2)},c_j^{(k_2)}\}_{j=1}^{k_2}$
\For{$i = 1, \ldots, k_1$}
    \State Factorize $p_i^{(k_1)}I_N-H_N$
\EndFor
\State Define the operator $\mathcal{G}$ using the stored factors
\State Generate Gaussian random matrix $V \in \mathbb{C}^{N \times p}$
\State Compute $Y=\mathcal{G}V$
\State Simultaneously solve
$(\mathcal{G}-s_j^{(k_2)}I_N)U_j=Y$ to tolerance $\tau$
\State Compute $W=\sum_{j=1}^{k_2}c_j^{(k_2)}U_j$
\State Compute
$\widehat n_{\mathrm{out}}=\mathrm{Re}\big[\sum_{j=1}^{p}
v_j^{*}(v_j-w_j)/p\big]$ and
$\widehat n_{\mathrm{in}}=N-\widehat n_{\mathrm{out}}$
\State \Return $\widehat n_{\mathrm{out}}$ and
$\widehat n_{\mathrm{in}}$
\end{algorithmic}
\end{algorithm}

Once $W$ has been computed, these estimates require only the inner
products $v_j^{*}(v_j-w_j)$ and their average; no additional shifted
solves are needed. The same correction applies to a direct filter.
For either matrix filter $R$, the uncorrected and corrected interior
estimates are, respectively,
\begin{equation*}
    \frac{1}{p}\mathrm{Re}\,\tr(V^{*}RV),
    \qquad
    N-\frac{1}{p}\mathrm{Re}\,\tr(V^{*}(I_N-R)V).
\end{equation*}
Both estimate $\mathrm{Re}\,\tr(R)$. The correction changes the sampling
fluctuation, not the filter or its deterministic approximation bias.
The moment identity \eqref{eq:gaussian_moments} yields
\begin{equation*}
    \mathbb{E}[\widehat\xi_{\mathrm{out}}]
    =\tr(I_N-r_{k_1,k_2}(H_N)).
\end{equation*}
Hence, when the spectrum avoids the buffer zone and the composite filter is
accurate on $\calI$ and $\calO$, $\widehat n_{\mathrm{out}}$ approximates
the number of eigenvalues in $\calO$, while $\widehat n_{\mathrm{in}}$
approximates the number in $\calI$. The algorithm provides no prescribed
classification for eigenvalues in
$\calD(r)\setminus\overline{\calD(-r)}$.

We now consider when the correction reduces sampling error and how the
filter degrees and probe count affect the computation. For the complex
trace estimator, sampling $I_N-r_{k_1,k_2}(H_N)$ instead of
$r_{k_1,k_2}(H_N)$ reduces variance precisely when
$\|I_N-r_{k_1,k_2}(H_N)\|_{\mathrm{F}}$
is smaller than $\|r_{k_1,k_2}(H_N)\|_{\mathrm{F}}$. This is plausible
when $\Lambda(H_N)\subset\calD(-r)$ and the composite matrix function is
close to $I_N$ in Frobenius norm. For highly nonnormal matrices, however,
scalar filter accuracy alone does not ensure such matrix-norm closeness.
The variance of the reported real part depends instead on the Hermitian
parts of these operators; both formulas are given in
Section~\ref{subsec:sampling_error}.

The inner degree $k_1$ must separate both target sets before the outer rule
is applied. A useful criterion is to require a margin $\delta>0$ such that
\begin{equation*}
    \mathrm{Re}\big(r_{\partial\calD,k_1}^{(\mathrm{T})}(z)\big)
    \geq\frac{1}{2}+\delta,
    \qquad z\in\calI,
\end{equation*}
and
\begin{equation*}
    \mathrm{Re}\big(r_{\partial\calD,k_1}^{(\mathrm{T})}(z)\big)
    \leq\frac{1}{2}-\delta,
    \qquad z\in\calO.
\end{equation*}
Increasing $k_1$ improves this separation and can accelerate the outer
GMRES iteration, but it requires more shifted factorizations and makes each
application of $\mathcal{G}$ more expensive. The outer degree $k_2$ controls
the final sharpening after the separation has been achieved. The number of
probe vectors $p$ controls sampling error and should be selected according
to the corrected operator's variance, not scalar approximation accuracy
alone.

These choices also affect computational cost. For a two-dimensional
five-point discretization, the factorization cost of
the inner operator is typically $\mathcal{O}(k_1N^{3/2})$. If multi-shift
GMRES requires $m$ iterations, its applications of $\mathcal{G}$ cost
$\mathcal{O}(mk_1pN\log N)$, in addition to block orthogonalization and
shift-update costs. For a three-dimensional seven-point discretization,
the corresponding leading terms are $\mathcal{O}(k_1N^2)$ and
$\mathcal{O}(mk_1pN^{4/3})$.

\subsection{Error decomposition and diagnostics}
\label{sec:error_decomposition}
We decompose the error in the exterior estimator defined in
\eqref{eq:corrected_count_estimators}. Let
$P:=\bbOne_{\calD}(H_N)$ be the exact spectral projector and
$R:=r_{k_1,k_2}(H_N)$ the composite matrix filter. The counts
$n_{\mathrm{in}}$ and $n_{\mathrm{out}}$ retain their definitions from
Section~\ref{subsec:rational_approx}. To account for finite-precision
linear solves, let $\widetilde W$ denote the computed approximation to the
block $W=RV$ defined in Section~\ref{subsec:ccc_algorithm}, and set
\begin{equation*}
    \widetilde\xi_{\mathrm{out}}
    :=\frac{1}{p}\tr\!\left(V^{*}(V-\widetilde W)\right).
\end{equation*}
Adding and subtracting the exact filtered quantities gives the identity
\begin{equation}\label{eq:total_error_decomposition}
    \widetilde\xi_{\mathrm{out}}-n_{\mathrm{out}}
    =E_{\mathrm{rat,out}}+E_{\mathrm{samp}}+E_{\mathrm{solve}},
\end{equation}
where
\begin{align*}
    E_{\mathrm{rat,out}}
    &:=\tr(P-R),\\
    E_{\mathrm{samp}}
    &:=\frac{1}{p}\tr\!\left(V^{*}(I_N-R)V\right)
    -\tr(I_N-R),\\
    E_{\mathrm{solve}}
    &:=\frac{1}{p}\tr\!\left(V^{*}(RV-\widetilde W)\right).
\end{align*}
The term $E_{\mathrm{rat,out}}=\tr(P-R)$ is the signed
rational-approximation error in the exterior count.
The term $E_{\mathrm{samp}}$ is the random fluctuation caused by using a
finite number of Gaussian probes instead of the exact filtered trace.
Finally, $E_{\mathrm{solve}}$ measures the numerical error introduced by
the inexact inner shifted solves and outer multi-shift GMRES iteration,
which cause $\widetilde W$ to differ from $RV$.
The computed interior count is
$\widetilde n_{\mathrm{in}}
:=N-\mathrm{Re}(\widetilde\xi_{\mathrm{out}})$, whereas the exact count
satisfies $n_{\mathrm{in}}=N-n_{\mathrm{out}}$. Therefore,
\begin{equation*}
    \widetilde n_{\mathrm{in}}-n_{\mathrm{in}}
    =-\mathrm{Re}\!\left(
    \widetilde\xi_{\mathrm{out}}-n_{\mathrm{out}}
    \right)
    =-\mathrm{Re}\!\left(
    E_{\mathrm{rat,out}}+E_{\mathrm{samp}}+E_{\mathrm{solve}}
    \right).
\end{equation*}
Equation~\eqref{eq:total_error_decomposition} provides the organizing
principle for the estimates and diagnostics below.

\textbf{Deterministic rational approximation.}
Define the composite scalar errors
\begin{equation*}
    \varepsilon_{\mathrm{in}}^{(k_1,k_2)}
    :=\sup_{z\in\calI}|1-r_{k_1,k_2}(z)|,
    \qquad\text{and}\qquad
    \varepsilon_{\mathrm{out}}^{(k_1,k_2)}
    :=\sup_{z\in\calO}|r_{k_1,k_2}(z)|.
\end{equation*}
If $\Lambda(H_N)\subset\calI\cup\calO$, then the spectral mapping identity
gives
\begin{equation}\label{eq:composite_count_error_bound}
    |E_{\mathrm{rat,out}}|
    \leq n_{\mathrm{in}}
    \varepsilon_{\mathrm{in}}^{(k_1,k_2)}
    +n_{\mathrm{out}}
    \varepsilon_{\mathrm{out}}^{(k_1,k_2)}.
\end{equation}
No such bound is asserted for eigenvalues in the buffer zone.

For comparison, consider a fixed contour and a fixed direct filter
$r_{\partial\calD,k}^{(\mathrm{T})}$. Define
\begin{equation*}
    e_k(z):=r_{\partial\calD,k}^{(\mathrm{T})}(z)
    -\bbOne_{\calD}(z).
\end{equation*}
Assume that the empirical spectral measures
$\mu_N=N^{-1}\sum_{i=1}^{N}\delta_{\lambda_i}$ converge weakly to $\mu$.
The following statement is conditional on this assumption. Suppose further
that the spectra avoid the poles and buffer zone, and that $e_k$ is bounded
and continuous on their common support. Then
\begin{equation*}
    \frac{1}{N}\tr(e_k(H_N))
    \longrightarrow
    \int_{\mathbb{C}}e_k(z)\,d\mu(z)=:C_k.
\end{equation*}
If $C_k\neq0$, the deterministic trace error is asymptotically linear in
$N$. This conditional result explains why a fixed direct filter eventually
loses absolute counting accuracy as the matrix dimension grows. The same
dimension dependence can occur for any fixed composite filter; the
composite construction does not remove the accumulation over the
spectrum. Its advantage is that it can make the scalar approximation
errors, and hence the coefficient of this growth, substantially smaller
without requiring a proportional increase in sparse factorizations.
Maintaining a fixed absolute counting accuracy as $N$ grows therefore
requires the scalar approximation error to decrease at least as
$\mathcal{O}(N^{-1})$. Here, the outer degree $k_2$ comes from a
trapezoidal discretization on the unit circle. For the corresponding
circular separation problem, this outer filter is nearly optimal and its
error decays exponentially with $k_2$ on separated target
sets~\cite{ComplexCompositeZolo,Trapexpconv}. Consequently, increasing
$k_2$ logarithmically with $N$ can compensate for the accumulation of the
scalar errors while retaining only $k_1$ sparse factorizations of shifted
versions of $H_N$. This statement concerns the outer circular filter and
does not assert near-optimality of the complete composite approximation
for a general region.

\textbf{Sampling fluctuation.}\label{subsec:sampling_error}
For $A\in\mathbb{C}^{N\times N}$ and $v\sim\mathcal{CN}(0_N,I_N)$, define
the complex variance by
\begin{equation*}
    \Var_{\mathbb{C}}(v^{*}Av)
    :=\mathbb{E}\left[
    |v^{*}Av-\mathbb{E}[v^{*}Av]|^2
    \right].
\end{equation*}
The Wick formula and \eqref{eq:gaussian_moments} give
\begin{equation}\label{eq:variance}
    \Var_{\mathbb{C}}(v^{*}Av)=\tr(A^{*}A)=\|A\|_{\mathrm{F}}^2.
\end{equation}
For the average over $p$ independent probes,
\begin{equation}\label{eq:p_variance}
    \Var_{\mathbb{C}}(\xi_p)=\frac{\|A\|_{\mathrm{F}}^2}{p},
    \qquad\text{and}\qquad
    \Var(\mathrm{Re}\,\xi_p)
    =\frac{\|(A+A^{*})/2\|_{\mathrm{F}}^2}{p}
    \leq\frac{\|A\|_{\mathrm{F}}^2}{p}.
\end{equation}
The complex variance need not equal the variance of the reported real
part. For $A=I_N$, both equal $N/p$.

A concentration estimate for a general complex matrix follows by writing
\begin{equation*}
    A_H:=\frac{A+A^{*}}{2},
    \qquad\text{and}\qquad
    A_S:=\frac{A-A^{*}}{2\imath},
\end{equation*}
and applying the Hanson--Wright inequality separately to the two Hermitian
quadratic forms $v^{*}A_Hv$ and $v^{*}A_Sv$~\cite{HWineq}. Applying this
argument to the block-diagonal matrix $p^{-1}I_p\otimes A$ and the stacked
Gaussian vector yields constants $C,c>0$ such that
\begin{equation}\label{eq:concentration_p}
    \mathbb{P}\left(
    |\xi_p-\mathbb{E}[\xi_p]|>t
    \right)
    \leq C\exp\left[-cp\min\left(
    \frac{t^2}{\|A\|_{\mathrm{F}}^2},
    \frac{t}{\|A\|_2}
    \right)\right].
\end{equation}
For the CCC exterior estimator, $A=I_N-R$. Hence,
\begin{equation*}
    \Var_{\mathbb{C}}(E_{\mathrm{samp}})
    =\frac{\|I_N-R\|_{\mathrm{F}}^2}{p}.
\end{equation*}
Directly sampling the interior filter instead gives variance
$\|R\|_{\mathrm{F}}^2/p$. The correction therefore reduces sampling
variance precisely when
\begin{equation*}
    \|I_N-R\|_{\mathrm{F}}<\|R\|_{\mathrm{F}}.
\end{equation*}
This condition is expected when $R$ is close to $I_N$ in Frobenius norm,
but it does not follow from scalar filter accuracy alone for a highly
nonnormal matrix. The norm of an oblique spectral projector can be large
because of nonorthogonality between its left and right invariant
subspaces. Thus, the matrix norm, rather than only the filter values at the
eigenvalues, governs the effectiveness of the correction.

\textbf{Inexact linear solves.}
Let $\Delta W:=\widetilde W-RV$. The contribution of all inner triangular
solves and outer multi-shift GMRES solves to the trace estimate satisfies
\begin{equation}\label{eq:solver_trace_error}
    |E_{\mathrm{solve}}|
    =\frac{1}{p}|\tr(V^{*}\Delta W)|
    \leq\frac{1}{p}\|V\|_{\mathrm{F}}\|\Delta W\|_{\mathrm{F}}.
\end{equation}
For a single linear system $Ax=b$ with computed solution $\widehat x$, let
$\rho:=b-A\widehat x$ denote its residual. Standard perturbation analysis
gives
\begin{equation*}
    \frac{\|x-\widehat x\|}{\|x\|}
    \leq\kappa(A)\frac{\|\rho\|}{\|b\|},
    \qquad
    \kappa(A):=\|A\|\|A^{-1}\|.
\end{equation*}
This estimate applies to the inner shifted systems and to the outer systems
in \eqref{eq:composite_matrix_action}. Their residuals are available during
the computation, while condition estimators can be used to assess the
corresponding amplification factors~\cite{demmel,condest,blockcondest}.
Together with \eqref{eq:solver_trace_error}, these quantities provide an
a posteriori diagnostic for the contribution of inexact solves. A complete
bound must account for the propagation of inner-solve errors through every
application of $\mathcal{G}$ in the outer Krylov iteration.

Finally, a computable total error bound must include all three
contributions to the returned count. Suppose that evaluated bounds
$\Delta_{\mathrm{rat}}$, $\Delta_{\mathrm{samp}}$, and
$\Delta_{\mathrm{solve}}$ control the corresponding errors jointly with
probability at least $1-\alpha$. Set
\begin{equation*}
    \Delta=\Delta_{\mathrm{rat}}+\Delta_{\mathrm{samp}}
    +\Delta_{\mathrm{solve}},
    \qquad
    \widetilde n_{\mathrm{out}}
    :=\mathrm{Re}(\widetilde\xi_{\mathrm{out}}).
\end{equation*}
The decomposition \eqref{eq:total_error_decomposition} then gives
\begin{equation*}
    |\widetilde n_{\mathrm{out}}-n_{\mathrm{out}}|\leq\Delta
\end{equation*}
on the same event. If the computed estimate satisfies
\begin{equation*}
    |\widetilde n_{\mathrm{out}}|+\Delta<\frac{1}{2},
\end{equation*}
the triangle inequality places the exact exterior count below one half.
Since this count is a nonnegative integer, it must be zero. The probability
that this procedure incorrectly certifies a zero count is at most
$\alpha$, inherited from the joint error bound.
The present implementation uses residual checks and repeated-sampling
behavior, but does not evaluate all three bounds needed for $\Delta$.
Its results therefore provide numerical evidence for a spectral bound
under the stated buffer-zone convention, rather than a complete
certificate.

\section{Numerical experiments}\label{sec:numerical}

The experiments address four aspects of the proposed method. First, we
compare the composite filter with direct trapezoidal discretization. Second,
the reciprocal two-dimensional problem tests the accuracy and scalability
of the CCC estimator. Third, the non-reciprocal problem demonstrates how
the wider PBC bound and the tighter Amoeba bound affect accuracy and
numerical stability. Finally, the three-dimensional problem probes a
predicted bulk spectral hole, which non-Bloch band theory expects to be
free of bulk eigenvalues.

All computations were performed on a server equipped with Intel Xeon Gold
6226R CPU (2.90 GHz), 32 physical cores, and 1 TB of memory. The MATLAB
R2023b implementation uses the default sparse LU factorization provided by
the four-output \texttt{lu} function. Parallelization uses MATLAB's
\texttt{spmd} and gives an observed speedup of approximately $24\times$.
The contour-estimator runtimes correspond to parallel execution. In the
timing tables, offline is the wall-clock time for preprocessing all $k_1$
inner shifts, including LU factorizations and condition estimates. Online
is the total runtime minus this preprocessing time; it includes other
setup and the subsequent trace evaluation. Unless stated otherwise, the
number of Gaussian probes is $p=10$ and the multi-shift GMRES tolerance is
$10^{-12}$. The inner degree $k_1$ is chosen as the smallest tested
multiple of $32$ for which the inner and outer target sets are separated
before the outer rule is applied. The reciprocal and non-reciprocal
two-dimensional composite trace scripts initialize MATLAB's random
generator with \texttt{rng(0)} and draw independent standard complex
Gaussian probes.

In the trace-estimation experiments, R and MS-R both use the direct
trapezoidal filter with $k_1$ contour poles. CR and MS-CR(CCC) apply the
$k_2$-degree outer rule to that same $k_1$-pole inner filter. Thus, all
four estimators require only the $k_1$ inner shifted factorizations. The
$k_1k_2$-pole direct trapezoidal rule used for the approximation comparison
below is not used for the R or MS-R trace estimates.

For small matrices, complete or high-precision eigendecompositions provide
reference spectral information. At larger dimensions, such reference
computations are unavailable. Deviations from $N$ in the enclosure tests
are therefore measured relative to the candidate count implied by the
proposed bound; they are not deviations from a computed exact count.

\subsection{Rational approximation and composite construction}
\label{subsec:composite_comparison}

This subsection examines the composite construction from three
complementary perspectives. We first visualize how the inner filter and
the M\"obius transformation separate the target sets. We then compare the
scalar and matrix-function errors of the composite and direct trapezoidal
filters and AAA--Zolotarev approximants at matched nominal total degrees.
Finally, we examine their values and pointwise errors on the spectrum of a
reciprocal system.

\begin{figure}[pos=!htbp]
\centering
\begin{subfigure}[b]{0.48\textwidth}
    \centering
    \includegraphics[width=\linewidth]{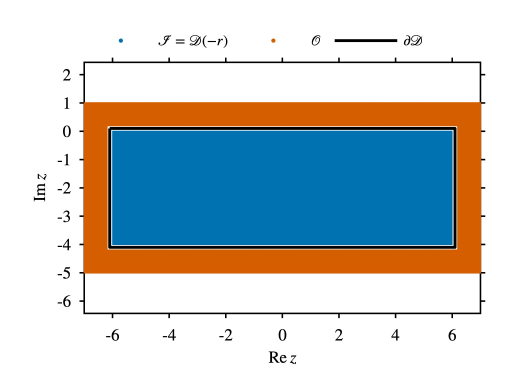}
\end{subfigure}
\hfill
\begin{subfigure}[b]{0.48\textwidth}
    \centering
    \includegraphics[width=\linewidth]{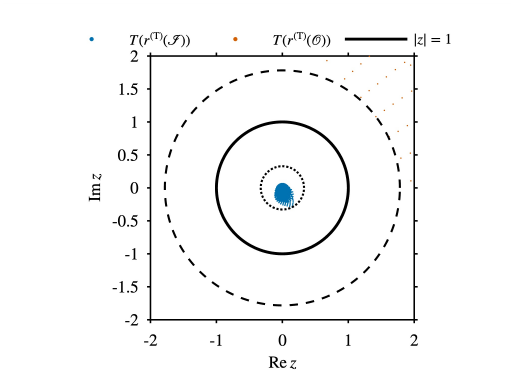}
\end{subfigure}
\caption{Geometric intuition behind the composite rule for the rectangular
contour used in Section~\ref{subsec:reciprocal}. Points sample the inner
and outer target sets in the complex plane; they are not matrix
eigenvalues. The transformed inner rational function
$T(r_{\partial\calD,k_1}^{(\mathrm{T})}(z))$
maps the interior region $\calI$ (blue) and the outer region $\calO$
(orange) to subsets lying on opposite sides of the unit circle. Black
denotes the contour: $\partial\calD$ in the left panel and the unit circle
in the right panel. The black dashed and dotted circles enclose the
transformed target sets. The outer trapezoidal filter is applied on the
unit circle, where its error decays exponentially on separated target
sets.}
\label{fig:Intuition}
\end{figure}

Figure~\ref{fig:Intuition} illustrates the geometric separation underlying
the composition. The map
$T(r_{\partial\calD,k_1}^{(\mathrm{T})}(z))$ sends $\calI$ and $\calO$ to
subsets that lie on opposite sides of the unit circle and can be enclosed
by two concentric circles. The outer trapezoidal filter is therefore
applied to separated sets on the two sides of a circular contour, for
which its approximation error decays exponentially with $k_2$.

\begin{figure}[pos=!htbp]
\centering
\begin{subfigure}[b]{0.48\textwidth}
    \centering
    \includegraphics[width=\linewidth]{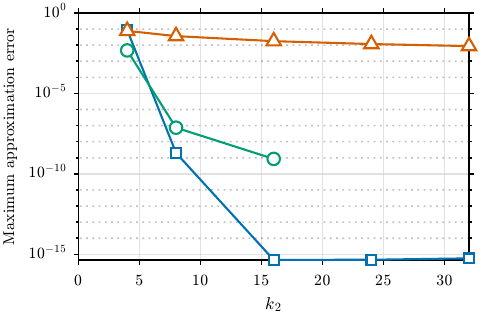}
\end{subfigure}
\hfill
\begin{subfigure}[b]{0.48\textwidth}
    \centering
    \includegraphics[width=\linewidth]{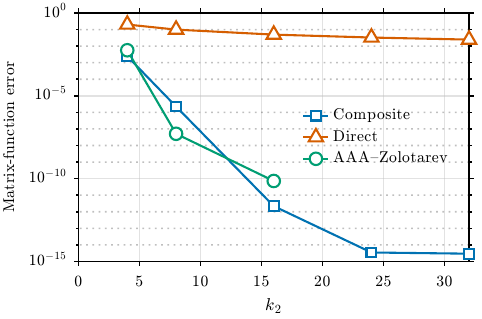}
\end{subfigure}
\caption{Composite, direct trapezoidal, and AAA--Zolotarev approximations
for a rectangular contour with $k_1=128$. Left: maximum scalar error on
the prescribed inner and outer test sets sampled on a $400\times400$
grid. Right: absolute matrix-function error
$\|I_{500}-r(H_{500})\|_{\mathrm{F}}$ for
$H_{500}=H_{\mathrm{OBC}}(20,1.25)$, the $N=500$ instance of
\eqref{eq:reciprocal} in Section~\ref{subsec:reciprocal}. For each
$k_2$, the composite
filter $r_{k_1,k_2}$, the direct trapezoidal filter
$r_{\partial\calD,k_1k_2}^{(\mathrm{T})}$, and the AAA--Zolotarev
approximant use the same nominal total degree at each common $k_2$ value,
with $k_1k_2$ poles for the latter two methods. The composite and direct
curves use $k_2\in\{4,8,16,24,32\}$; the AAA--Zolotarev curve is shown
at $k_2\in\{4,8,16\}$.}
\label{fig:degree_comparison}
\end{figure}

We next quantify the gain from the outer composition for a rectangular
contour. Let $\calI_h\subset\calI$ and $\calO_h\subset\calO$ denote the
finite inner and outer test sets used in the computation. For a rational
filter $r$, the reported scalar error is
\begin{equation*}
e_{\mathrm{scalar}}(r)
=\max\left\{
\max_{z\in\calI_h}|1-r(z)|,
\max_{z\in\calO_h}|r(z)|
\right\}.
\end{equation*}
Thus, this quantity is a sampled maximum rather than a supremum over the
unbounded set $\calO$. The matrix test uses the absolute Frobenius error
$e_{\mathrm{matrix}}(r)=\|I_{500}-r(H_{500})\|_{\mathrm{F}}$; all
eigenvalues of the test matrix lie in the inner target set, so $I_{500}$
is the desired projector. Figure~\ref{fig:degree_comparison} compares
the scalar and matrix-function errors of the three approximations at
matched nominal total degrees. The AAA--Zolotarev construction uses the
same inner and outer boundary sets; its higher construction cost limits
the number of sampled degrees. The parameters are given in the caption.

\begin{figure}[pos=!htbp]
\centering
\begin{subfigure}[b]{0.32\textwidth}
    \centering
    \includegraphics[width=\linewidth]{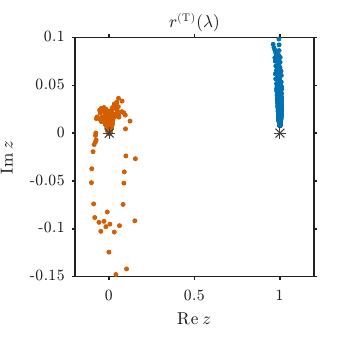}
\end{subfigure}
\hfill
\begin{subfigure}[b]{0.32\textwidth}
    \centering
    \includegraphics[width=\linewidth]{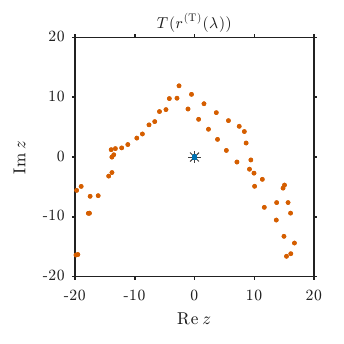}
\end{subfigure}
\hfill
\begin{subfigure}[b]{0.32\textwidth}
    \centering
    \includegraphics[width=\linewidth]{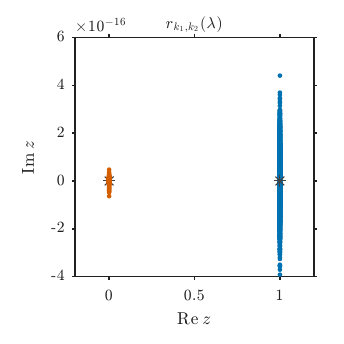}
\end{subfigure}
\caption{Three stages of the composite rational approximation for the
reciprocal PBC bound with $k_1=k_2=256$ and $N=3150$. From left to right:
the inner trapezoidal approximation, its image under the M\"obius map, and
the final composite approximation. Blue points represent the mapped
eigenvalues of the open-boundary matrix $H_N$ in the inner target region,
orange points represent mapped sample points in the outer target region,
and gray stars mark the target values.}
\label{fig:TrVSComp}
\end{figure}

We then examine the construction on the reciprocal PBC bound.
Figure~\ref{fig:TrVSComp} displays the output of the inner trapezoidal
filter, its image under the M\"obius map, and the final composite output.
The inner filter first separates the prescribed target sets, and the outer
circular filter sharpens their images toward the target values $1$ and
$0$. These values are fixed by the indicator function: each interior
eigenvalue contributes one to the exact projector trace, whereas each
exterior eigenvalue contributes zero.

Figure~\ref{fig:TrVSComp} plots the mapped values themselves in the complex
plane. Here, PBC refers to the candidate spectral bound, while the
discrete eigenvalues are computed with OBC. The blue points are the
eigenvalues $\lambda$ of $H_N$ after applying the filter, while the
orange points are the sampled outer test set $\calO_h$ after applying
the same filter. Thus, the orange points near
zero are expected: the target value on $\calO_h$ is zero, whereas the
target value for the blue points in the inner set is one.

\begin{figure}[pos=!htbp]
\centering
\includegraphics[height=0.185\textheight]{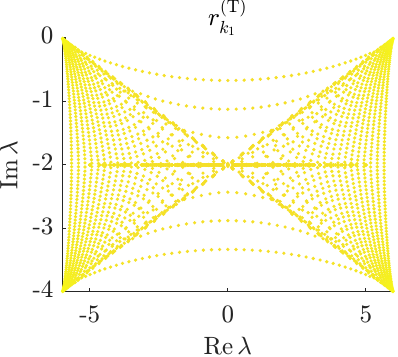}\hfill
\includegraphics[height=0.185\textheight]{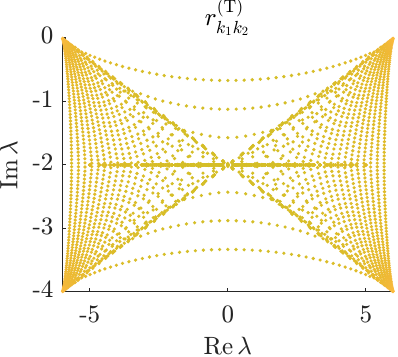}\hfill
\includegraphics[height=0.185\textheight]{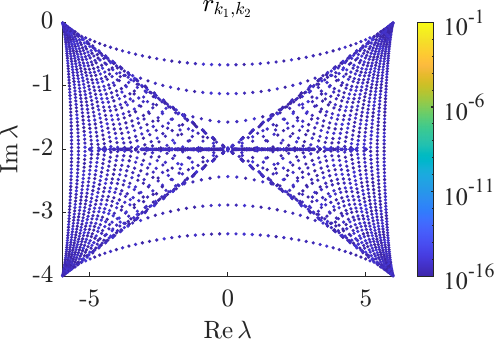}
\caption{Pointwise interior error $|r(\lambda)-1|$ at eigenvalues of the
reciprocal system under OBC with $N=3150$, shown on a logarithmic color
scale from $10^{-16}$ to $10^{-1}$. Values below $10^{-16}$ are clipped to
$10^{-16}$ for visualization. Left:
trapezoidal rule with degree $k_1$; middle: trapezoidal rule with degree
$k_1k_2$; right: composite rule with degrees $(k_1,k_2)$. The composite
function reaches the plotting floor, while the direct trapezoidal formula
of comparable nominal total degree remains less accurate.}
\label{fig:TrVSComp2}
\end{figure}

Figure~\ref{fig:TrVSComp2} uses a different visualization. Its coordinates
are the original eigenvalues of the open-boundary matrix $H_N$, not their
mapped values, and the color records the pointwise error
$|r(\lambda)-1|$. All eigenvalues in this
test belong to the inner target region. The composite values reach the
plotting floor of $10^{-16}$, meaning that the error is clipped at that
level for visualization, while the direct trapezoidal formula of matched
nominal total degree remains several orders of magnitude less accurate.

These results show the composite filter's accuracy gain at matched nominal
degree. Here, the high-degree direct trapezoidal and AAA--Zolotarev
benchmarks use $k_1k_2$ poles, whereas the composite construction retains
only $k_1$ factorizations of shifted versions of
$H_N$; the outer degree $k_2$ is handled by the shared Krylov basis in
multi-shift GMRES. Thus, increasing $k_2$ sharpens the composite filter
without a proportional increase in sparse factorization cost. The
AAA--Zolotarev curves compare approximation errors only; their
construction and evaluation costs are not assessed here.

\subsection{Reciprocal two-dimensional system}
\label{subsec:reciprocal}

Consider a rectangular domain $\Omega$ discretized by $N_x$ grid points in
the $x$-direction and $N_y=\lceil1.25N_x\rceil$ grid points in the
$y$-direction, so that $N=N_xN_y$. The on-site hopping term at each site
$(x_i,y_i)$ is $-2\imath$. The nearest-neighbor hopping to sites
$(x_i\pm1,y_i)$ along the $x$-direction is $\imath$. The diagonal-neighbor
hopping to sites $(x_i+1,y_i+1)$ and $(x_i-1,y_i-1)$ is $3$. Using the
shift operators
\begin{equation*}
T_{xf} = \begin{bmatrix} 0 & 1 & & \\ & \ddots & \ddots & \\ & & \ddots & 1
\\ & & & 0 \end{bmatrix}_{N_x \times N_x}, \quad\text{and}\quad
T_{xb} = T_{xf}^{\top},
\end{equation*}
with $T_{yf}$ and $T_{yb}$ defined analogously, the reciprocal operator is
\begin{equation}\label{eq:reciprocal}
H_{\Omega,N}
=I_{N_y}\otimes(-2\imath\,I_{N_x})
+I_{N_y}\otimes\big(\imath(T_{xf}+T_{xb})\big)
+T_{yf}\otimes(3T_{xf})+T_{yb}\otimes(3T_{xb}).
\end{equation}
The off-axis hopping terms appear as diagonal connections in the
rectangular coordinates. After a rotation of the lattice, this connectivity
is equivalent to a five-point finite-difference stencil on a diamond-shaped
domain. Since each hopping amplitude agrees with that of the reverse
connection, $H_{\Omega,N}$ defines a reciprocal system. We next test the
spectral enclosure predicted for this model.

For the reciprocal system defined by \eqref{eq:reciprocal}, the PBC and
Amoeba bounds coincide and form the rectangle with corners $z_1 = -6.0$,
$z_2 = -6.0 - 4.0\imath$, $z_3 = 6.0 - 4.0\imath$, and $z_4 = 6.0$
\cite{squarebound}. We define $\partial\calD$ as the positively oriented
boundary of the rectangle with vertices
\begin{equation*}
\zeta_1=-6.1+0.1\imath,\quad
\zeta_2=-6.1-4.1\imath,\quad
\zeta_3=6.1-4.1\imath,\quad
\zeta_4=6.1+0.1\imath,
\end{equation*}
listed in counterclockwise order. Thus, the PBC/Amoeba rectangle is
$\overline{\calD(-0.1)}$. We set $k_1=k_2=128$ for the trace-estimation
experiments.

\begin{figure*}[pos=!t]
\centering
\captionsetup{justification=raggedright,singlelinecheck=false}
\begin{subfigure}[t]{0.32\textwidth}
    \centering
    \includegraphics[width=\linewidth]{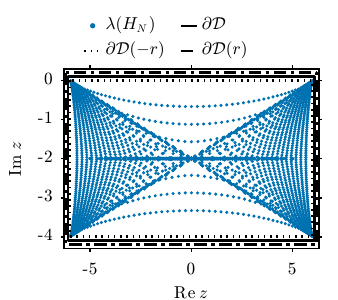}
    \caption{Reciprocal system at $N=3150$. The solid, dotted, and
    dash-dotted black curves denote $\partial\calD$,
    $\partial\calD(-r)$, and $\partial\calD(r)$, respectively.}
    \label{fig:OBC_PBC}
\end{subfigure}
\hfill
\begin{subfigure}[t]{0.32\textwidth}
    \centering
    \includegraphics[width=\linewidth]{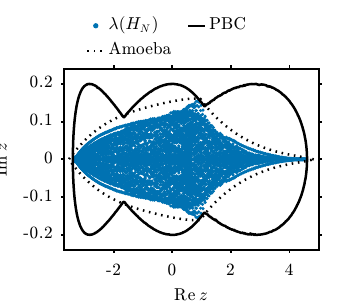}
    \caption{Non-reciprocal system at $N=7843$. The solid and dotted
    black curves denote the PBC and Amoeba boundaries,
    respectively.}
    \label{fig:nonrecip_bds}
\end{subfigure}
\hfill
\begin{subfigure}[t]{0.32\textwidth}
    \centering
    \includegraphics[width=\linewidth]{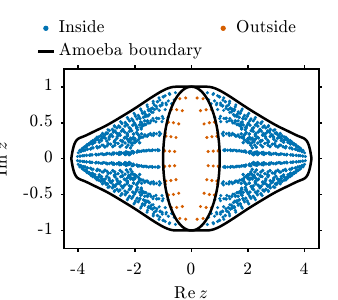}
    \caption{Three-dimensional system at $N=2{,}000$. The black
    curves are the outer and inner Amoeba boundaries; the region
    between them is the Amoeba region.}
    \label{fig:3D_Amoeba}
\end{subfigure}
\caption{Spectral-region plots for the reciprocal, non-reciprocal,
and three-dimensional systems. In all panels, blue and orange points
denote eigenvalues inside and outside the corresponding Amoeba region,
respectively.}
\label{fig:spectral_regions}
\end{figure*}

\begin{figure}[pos=!htbp]
\centering
\begin{minipage}[t]{0.48\textwidth}
    \centering
    \includegraphics[width=\linewidth]{%
    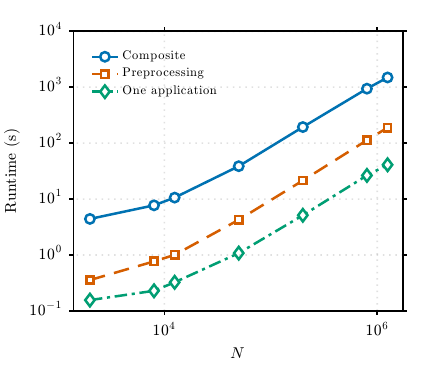}
    \ExplSyntaxOn
    \dim_set:Nn \l_fig_width_dim { \linewidth }
    \ExplSyntaxOff
    \caption{Reciprocal system (PBC/Amoeba bound): runtime scaling with
    matrix dimension on a log-log scale. ``Composite'' denotes the total
    runtime of Algorithm~\ref{alg:composite_trace}; ``Preprocessing'' is
    the preprocessing time, and ``One application'' is the cost of one
    application of the operator $G$. The largest case,
    $N=1{,}250{,}000$, completes in $1491$ seconds.}
    \label{fig:OBCruntime}
\end{minipage}
\hfill
\begin{minipage}[t]{0.48\textwidth}
    \centering
    \includegraphics[width=\linewidth]{%
    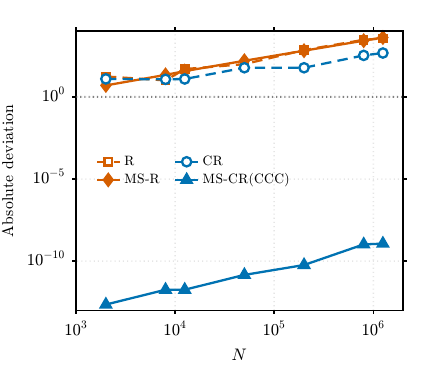}
    \ExplSyntaxOn
    \dim_set:Nn \l_fig_width_dim { \linewidth }
    \ExplSyntaxOff
    \caption{Reciprocal system (PBC/Amoeba bound): absolute deviations
    from the candidate count as a function of matrix dimension. R and
    CR denote the uncorrected direct and composite estimators,
    respectively, while MS-R and MS-CR(CCC)
    denote their corrected versions. The dotted line marks unit
    absolute deviation.}
    \label{fig:mtraceE}
\end{minipage}
\end{figure}

The numerical results are organized as follows.
Figure~\ref{fig:OBC_PBC} shows the spectral bound, eigenvalue distribution,
and target-region boundaries, while Table~\ref{tab:reciprocal_info}
summarizes the matrix, factorization, timing, and GMRES data.
Figure~\ref{fig:OBCruntime} displays the runtime breakdown, and
Figure~\ref{fig:mtraceE} compares the absolute deviations of the direct
and composite estimators, with and without corrected trace estimation.

\begin{table}[!htbp]
\centering
\caption{Matrix information for the reciprocal system with $N_y = \lceil
1.25 N_x \rceil$ and $N = N_x N_y$. Here, nnz denotes the number of
nonzero entries. LU size is the total memory for all $k_1$ inner-shift
factorizations. Offline and online follow the timing definitions above; all
times are in seconds.}
\label{tab:reciprocal_info}
\begin{tabular}{crrr@{\(\,\times\,\)}lr@{\(\,\times\,\)}l
    r@{\(\,\times\,\)}lr@{\(\,\times\,\)}lc}
    \toprule
    $N_x$ & $N$ & nnz & \multicolumn{2}{c}{LU size (GB)}
    & \multicolumn{2}{c}{\texttt{Eig}}
    & \multicolumn{2}{c}{Offline}
    & \multicolumn{2}{c}{Online} & GMRES \\
    \midrule
    40 & 2,000 & 9,722 & $1.33$ & $10^{-1}$ & $8.18$ & $10^0$
    & $3.57$ & $10^{-1}$ & $4.06$ & $10^0$ & 15 \\
    80 & 8,000 & 39,442 & $6.08$ & $10^{-1}$ & $4.65$ & $10^2$
    & $7.69$ & $10^{-1}$ & $6.96$ & $10^0$ & 18 \\
    100 & 12,500 & 61,802 & $1.18$ & $10^{0}$ & $1.71$ & $10^3$
    & $1.01$ & $10^0$ & $9.61$ & $10^0$ & 19 \\
    200 & 50,000 & 248,602 & $5.88$ & $10^{0}$
    & \multicolumn{2}{c}{--} & $4.25$ & $10^0$
    & $3.44$ & $10^1$ & 21 \\
    400 & 200,000 & 997,202 & $3.10$ & $10^{1}$
    & \multicolumn{2}{c}{--} & $2.15$ & $10^1$
    & $1.72$ & $10^2$ & 22 \\
    800 & 800,000 & 3,994,402 & $1.58$ & $10^2$
    & \multicolumn{2}{c}{--} & $1.13$ & $10^2$
    & $8.28$ & $10^2$ & 23 \\
    1000 & 1,250,000 & 6,243,002 & $2.50$ & $10^2$
    & \multicolumn{2}{c}{--} & $1.89$ & $10^2$
    & $1.30$ & $10^3$ & 23 \\
    \bottomrule
\end{tabular}
\end{table}

\FloatBarrier

The structural and timing results show that the number of nonzero entries
grows linearly with $N$, as expected from the rotated five-point
connectivity, while the LU storage increases by approximately a factor of
$5$ when the matrix dimension quadruples. The total runtime is
approximately linear on the log-log scale over the tested dimensions. The
largest case, $N=1{,}250{,}000$, completed in 1491 seconds (approximately
24 minutes) using Algorithm~\ref{alg:composite_trace}; a dense
eigendecomposition or direct application of a degree-$k_1k_2$ trapezoidal
rule would be computationally infeasible at this scale. GMRES
orthogonalization and vector operations are also substantial and are
comparable in cost to the direct trace estimator. With
$n_{\mathrm{gmres}}=15$--$23$, the orthogonalization cost scales as
$n_{\mathrm{gmres}}^2pN$, which is comparable at these dimensions to the
triangular-solve cost $n_{\mathrm{gmres}}pN\log N$. This overhead becomes
relatively less significant for higher-dimensional problems with more
complex connectivity patterns.

The eigenvalue distribution lies within the candidate PBC/Amoeba
enclosure. Figure~\ref{fig:mtraceE} shows that the uncorrected composite
estimator has smaller absolute deviations than the direct estimator at the
larger dimensions. Corrected composite estimation reduces the deviations
far below $1$, whereas the corrected direct estimator remains on the same
scale as its uncorrected counterpart. This behavior indicates that the
composite filter reduces the dominant fixed-degree approximation error and
makes the correction effective. The results provide numerical evidence
consistent with the reciprocal PBC/Amoeba bound through
$N=1{,}250{,}000$.

\subsection{Non-reciprocal two-dimensional system}
\label{subsec:nonreciprocal}

Consider a disk-shaped domain
\begin{equation*}
\Omega=\left\{(x,y): \sqrt{(x-1/2)^2+(y-1/2)^2} < 1/2\right\}.
\end{equation*}
The nearest-neighbor hopping amplitudes to $(x_i\pm1,y_i)$ and
$(x_i,y_i\pm1)$ are set to $1$. The next-nearest-neighbor amplitudes to
$(x_i-2,y_i)$ and $(x_i,y_i-2)$ are $0.2$, whereas those to $(x_i+2,y_i)$
and $(x_i,y_i+2)$ are $0.1$. Using the same shift operators, the resulting
matrix on $\widehat{\Omega}$ is
\begin{equation}\label{eq:nonreciprocal}
\begin{split}
    H_{\widehat{\Omega}, N_x N_y} &= I_{N_y} \otimes (T_{xf} + T_{xb}) +
    (T_{yf} + T_{yb}) \otimes I_{N_x} + I_{N_y} \otimes (0.2 T_{xb}^2) \\
    &\quad + T_{yb}^2 \otimes (0.2 I_{N_x}) + I_{N_y} \otimes (0.1 T_{xf}^2)
    + T_{yf}^2 \otimes (0.1 I_{N_x}),
\end{split}
\end{equation}
and the subdomain restriction $\Omega\subset\widehat{\Omega}$ yields the
final operator $H_{\Omega,N}$.

For the non-reciprocal system defined by \eqref{eq:nonreciprocal}, let
$\mathcal{B}_{\mathrm{PBC}}$ and $\mathcal{B}_{\mathrm{A}}$ denote the
bounded open
regions enclosed by the PBC and Amoeba curves in
Figure~\ref{fig:nonrecip_bds}. The PBC curve is reconstructed from sampled
PBC spectral data, whereas the Amoeba curve is represented by four
piecewise quintic segments. The latter is strictly contained in the former,
and both are elongated, making the contour approximation particularly
challenging~\cite{NCMRF}.

For the PBC experiment, we define
$\calD_{\mathrm{PBC}}=\mathcal{B}_{\mathrm{PBC}}(0.1)$ and place the
quadrature
poles on $\partial\calD_{\mathrm{PBC}}$. Thus, the plotted PBC boundary is
$\partial\calD_{\mathrm{PBC}}(-0.1)$, and the candidate enclosure is
$\overline{\calD_{\mathrm{PBC}}(-0.1)}$. We use $k_1=k_2=128$ and test
$N_x=N_y\in\{50,100,200,400,800,1000\}$, with
$N\sim\pi N_x^2/4$. For the Amoeba experiment, we analogously
define $\calD_{\mathrm{A}}=\mathcal{B}_{\mathrm{A}}(0.1)$ and use
$\partial\calD_{\mathrm{A}}$ as the contour, with $k_1=k_2=256$. The
computations complete through $N_x=200$; at $N_x=400$, the shifted systems
become too ill-conditioned for the current double-precision implementation.

\begin{figure}[pos=!htbp]
\centering
\begin{minipage}[t]{0.48\textwidth}
    \centering
    \includegraphics[width=\linewidth]{%
    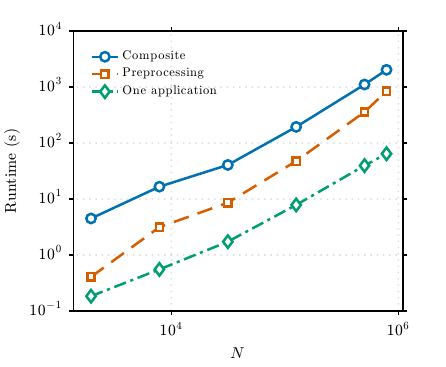}
    \ExplSyntaxOn
    \dim_set:Nn \l_fig_width_dim { \linewidth }
    \ExplSyntaxOff
    \caption{Non-reciprocal system (PBC bound): runtime scaling with
    matrix dimension on a log-log scale. ``Composite'' denotes the total
    runtime of Algorithm~\ref{alg:composite_trace}; ``Preprocessing'' is
    the preprocessing time, and ``One application'' is the cost of one
    application of the operator $G$. The largest case,
    $N=785{,}347$, completes in $2045.8$ seconds.}
    \label{fig:nonrecip_PBC_runtime}
\end{minipage}
\hfill
\begin{minipage}[t]{0.48\textwidth}
    \centering
    \includegraphics[width=\linewidth]{%
    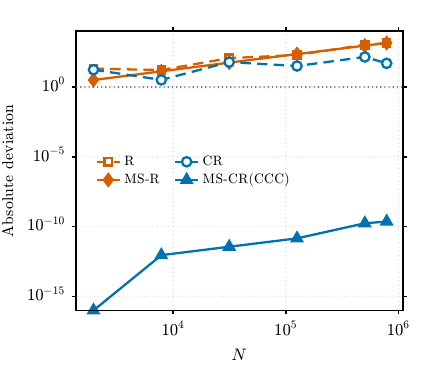}
    \ExplSyntaxOn
    \dim_set:Nn \l_fig_width_dim { \linewidth }
    \ExplSyntaxOff
    \caption{Non-reciprocal system (PBC bound): absolute deviations from
    the candidate count as a function of matrix dimension. R and CR
    denote the uncorrected direct and composite estimators, respectively,
    while MS-R and MS-CR(CCC) denote their
    corrected versions. The dotted line marks unit
    absolute deviation.}
    \label{fig:nonrecip_PBC_mtraceE}
\end{minipage}
\end{figure}

\begin{figure}[pos=!htbp]
\centering
\begin{minipage}[t]{0.48\textwidth}
    \centering
    \includegraphics[width=\linewidth]{%
    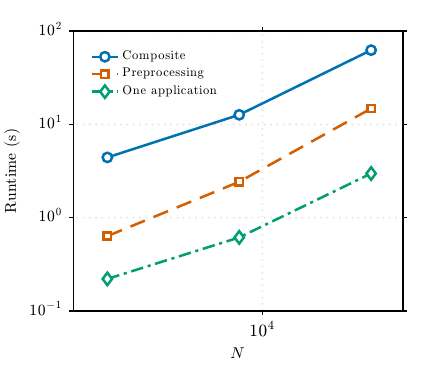}
    \ExplSyntaxOn
    \dim_set:Nn \l_fig_width_dim { \linewidth }
    \ExplSyntaxOff
    \caption{Non-reciprocal system with the Amoeba bound: runtime and its
    principal components for the three completed cases.}
    \label{fig:nonrecip_Amoeba_runtime}
\end{minipage}
\hfill
\begin{minipage}[t]{0.48\textwidth}
    \centering
    \includegraphics[width=\linewidth]{%
    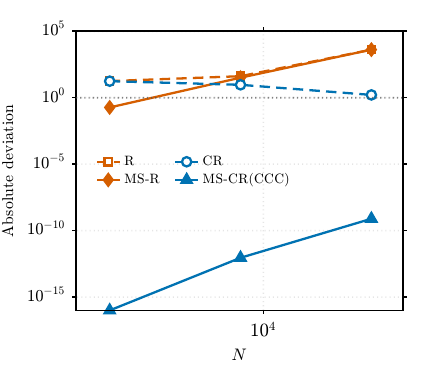}
    \ExplSyntaxOn
    \dim_set:Nn \l_fig_width_dim { \linewidth }
    \ExplSyntaxOff
    \caption{Non-reciprocal system with the Amoeba bound: absolute
    deviations for the completed cases. The method labels follow
    Figure~\ref{fig:mtraceE}, and the dotted line indicates unit absolute
    deviation.}
    \label{fig:nonrecip_Amoeba_mtraceE}
\end{minipage}
\end{figure}

The numerical results are organized as follows.
Figure~\ref{fig:nonrecip_bds} compares the two candidate boundaries and the
eigenvalue distribution. For the PBC experiment,
Table~\ref{tab:nonreciprocal_pbc_info} summarizes the matrix, timing, and
GMRES data, Figure~\ref{fig:nonrecip_PBC_runtime} shows the runtime
breakdown, and Figure~\ref{fig:nonrecip_PBC_mtraceE} compares the four trace
estimators. For the Amoeba experiment,
Table~\ref{tab:nonreciprocal_amoeba_info} reports the corresponding matrix,
timing, and GMRES data, Figure~\ref{fig:nonrecip_Amoeba_runtime} shows the
runtime breakdown, and Figure~\ref{fig:nonrecip_Amoeba_mtraceE} compares the
four trace estimators.

\begin{table}[!htbp]
\centering
\caption{Matrix information for the non-reciprocal system with $N_y = N_x$
and $N\sim\pi N_x^2/4$, using the PBC contour. LU size is the
total memory for all $k_1$ inner-shift factorizations. Offline covers all
$k_1$ inner shifts; online is the remaining runtime. All times are in
seconds.}
\label{tab:nonreciprocal_pbc_info}
\begin{tabular}{crrr@{\(\,\times\,\)}lr@{\(\,\times\,\)}l
    r@{\(\,\times\,\)}lr@{\(\,\times\,\)}lc}
    \toprule
    $N_x$ & $N$ & nnz & \multicolumn{2}{c}{LU size (GB)}
    & \multicolumn{2}{c}{\texttt{Eig}}
    & \multicolumn{2}{c}{Offline}
    & \multicolumn{2}{c}{Online} & GMRES \\
    \midrule
    50 & 1,959 & 15,076 & $4.30$ & $10^{-1}$ & $2.57$ & $10^0$
    & $4.06$ & $10^{-1}$ & $4.09$ & $10^0$ & 13 \\
    100 & 7,843 & 61,548 & $2.72$ & $10^{0}$ & $1.89$ & $10^2$
    & $3.14$ & $10^0$ & $1.35$ & $10^1$ & 14 \\
    200 & 31,415 & 248,924 & $1.47$ & $10^{1}$
    & \multicolumn{2}{c}{--} & $8.60$ & $10^0$
    & $3.21$ & $10^1$ & 15 \\
    400 & 125,627 & 1,000,220 & $7.85$ & $10^1$
    & \multicolumn{2}{c}{--} & $4.77$ & $10^1$
    & $1.47$ & $10^2$ & 15 \\
    800 & 502,623 & 4,011,388 & $4.18$ & $10^2$
    & \multicolumn{2}{c}{--} & $3.61$ & $10^2$
    & $7.56$ & $10^2$ & 15 \\
    1000 & 785,347 & 6,270,780 & $6.77$ & $10^2$
    & \multicolumn{2}{c}{--} & $8.45$ & $10^2$
    & $1.20$ & $10^3$ & 15 \\
    \bottomrule
\end{tabular}
\end{table}

\begin{table}[!htbp]
\centering
\caption{Matrix information for the non-reciprocal system with $N_y = N_x$
and $N\sim\pi N_x^2/4$, using the Amoeba contour. LU size is the
total memory for all $k_1$ inner-shift factorizations. Offline covers all
$k_1$ inner shifts; online is the remaining runtime. All times are in
seconds. Only the completed cases are reported.}
\label{tab:nonreciprocal_amoeba_info}
\begin{tabular}{crrr@{\(\,\times\,\)}lr@{\(\,\times\,\)}l
    r@{\(\,\times\,\)}lr@{\(\,\times\,\)}lc}
    \toprule
    $N_x$ & $N$ & nnz & \multicolumn{2}{c}{LU size (GB)}
    & \multicolumn{2}{c}{\texttt{Eig}}
    & \multicolumn{2}{c}{Offline}
    & \multicolumn{2}{c}{Online} & GMRES \\
    \midrule
    50 & 1,959 & 15,076 & $8.61$ & $10^{-1}$ & $2.57$ & $10^0$
    & $6.35$ & $10^{-1}$ & $3.80$ & $10^0$ & 9 \\
    100 & 7,843 & 61,548 & $5.44$ & $10^{0}$ & $1.89$ & $10^2$
    & $2.43$ & $10^0$ & $1.03$ & $10^1$ & 10 \\
    200 & 31,415 & 248,924 & $2.93$ & $10^{1}$
    & \multicolumn{2}{c}{--} & $1.48$ & $10^1$
    & $4.79$ & $10^1$ & 12 \\
    \bottomrule
\end{tabular}
\end{table}

For the PBC contour, the number of nonzero entries grows linearly with $N$,
whereas the LU storage grows more rapidly because the non-reciprocal
connectivity produces more fill than in the reciprocal example. The largest
case, $N=785{,}347$, completes in $2045.8$ seconds. The GMRES iteration
count rises from $13$ to $15$ and then remains constant. The uncorrected
composite estimator is more accurate than the uncorrected direct estimator
at the larger dimensions, while corrected composite estimation reduces the
absolute deviation to approximately $10^{-10}$ or below. The corresponding
direct correction does not produce a comparable reduction. These results
provide numerical evidence consistent with the PBC bound.

The Amoeba contour is computationally more demanding despite enclosing a
smaller region. For the three completed cases, GMRES takes $9$--$12$
iterations, and corrected composite estimation again gives deviations far
below $1$. At $N_x=400$, however, the condition number of a shifted system
exceeds $10^{12}$ and the computation terminates before producing a count.
Even a local eigenvalue computation near the critical shift is precision
sensitive: double precision produces apparent eigenvalues outside the
Amoeba bound, whereas quadruple precision places them inside. This behavior
is consistent with strong pseudospectral effects~\cite{Pseudospectra}:
the tighter
Amoeba contour passes closer to a region of large resolvent norm than the
wider PBC contour. The high-precision comparison does not identify the
limiting essential spectrum, but it indicates that selective
high-precision solves or explicit condition diagnostics are needed to
extend the accessible dimensions.

\subsection{Three-dimensional system and spectral-hole detection}
\label{subsec:three_dimensional}

The three-dimensional example assigns spin-up and spin-down degrees of
freedom to each lattice site in the unit cube $[0,1]^{3}$. We use the
$2\times2$ Pauli matrices
\begin{equation*}
    \sigma_x= 
    \begin{bmatrix}
    0 & 1 \\
    1 & 0
    \end{bmatrix},
    \quad
    \sigma_y= 
    \begin{bmatrix}
    0 & -\imath \\
    \imath & 0
    \end{bmatrix},
    \quad\text{and}\quad
    \sigma_z = 
    \begin{bmatrix}
    1 & 0 \\
    0 & -1    
    \end{bmatrix}.
\end{equation*}
The resulting matrix on $\Omega=[0,1]^3$ is
\begin{align*}
    H_{\Omega,N} &= I_{N_z} \otimes I_{N_y} \otimes I_{N_x} \otimes
    (2\sigma_z) \\
    &\quad + I_{N_z} \otimes I_{N_y} \otimes T_{xf} \otimes
    \Big(\frac{\sigma_x}{2\imath}-\frac{\sigma_z}{2}\Big)
    + I_{N_z} \otimes I_{N_y} \otimes T_{xb} \otimes
    \Big(-\frac{\sigma_x}{2\imath}-\frac{\sigma_z}{2}\Big) \\
    &\quad + I_{N_z} \otimes T_{yf} \otimes I_{N_x} \otimes
    \Big(-\frac{I_2}{2}-\frac{\sigma_z}{2}\Big)
    + I_{N_z} \otimes T_{yb} \otimes I_{N_x} \otimes
    \Big(\frac{I_2}{2}-\frac{\sigma_z}{2}\Big) \\
    &\quad + T_{zf} \otimes I_{N_y} \otimes I_{N_x} \otimes
    \Big(\frac{\sigma_y}{2\imath}-\frac{\sigma_z}{2}\Big)
    + T_{zb} \otimes I_{N_y} \otimes I_{N_x} \otimes
    \Big(-\frac{\sigma_y}{2\imath}-\frac{\sigma_z}{2}\Big).
\end{align*}

Both the PBC and Amoeba descriptions of the three-dimensional system
predict a unit-disk hole in the spectrum. We therefore set
\begin{equation*}
\calD=\{z\in\bbC:|z|<1\},
\qquad
\partial\calD=\{z\in\bbC:|z|=1\},
\end{equation*}
and use $k_1=k_2=256$. Unlike the enclosure experiments, this test seeks
the number of eigenvalues in $\calD$. Any reliably positive count therefore
provides evidence against the predicted hole. We impose no positive buffer
radius, so the computation tests the empty-hole prediction directly but
does not provide a buffer-zone error certificate under the convention of
Section~\ref{subsec:rational_approx}.

\begin{figure}[pos=H]
\centering
\begin{minipage}[t]{0.48\textwidth}
    \centering
    \includegraphics[width=\linewidth]{%
    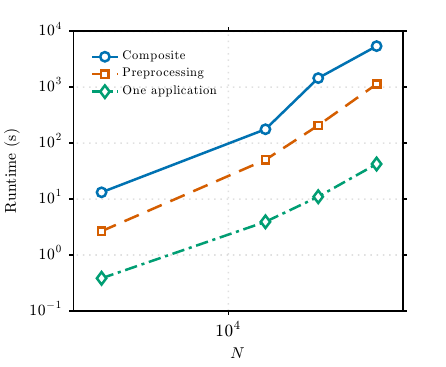}
    \ExplSyntaxOn
    \dim_set:Nn \l_fig_width_dim { \linewidth }
    \ExplSyntaxOff
    \caption{Three-dimensional system: runtime and its principal components
    over the tested matrix dimensions.}
    \label{fig:3D_runtime}
\end{minipage}
\hfill
\begin{minipage}[t]{0.48\textwidth}
    \centering
    \includegraphics[width=\linewidth]{%
    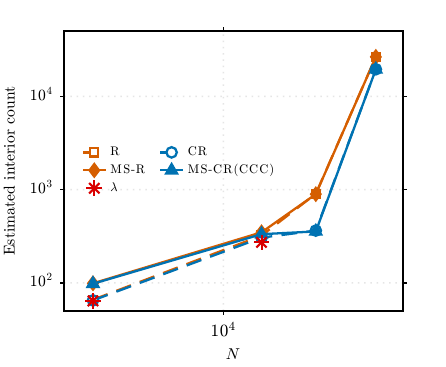}
    \ExplSyntaxOn
    \dim_set:Nn \l_fig_width_dim { \linewidth }
    \ExplSyntaxOff
    \caption{Three-dimensional system: estimated eigenvalue counts inside
    the unit circle. R and CR are the uncorrected direct and composite
    estimators, while MS-R and MS-CR(CCC) are their corrected versions.
    Red stars indicate counts obtained by direct eigendecomposition.}
    \label{fig:3D_Amoeba_trace}
\end{minipage}
\end{figure}

We take $N_x=N_y=N_z\in\{10,20,25,32\}$, so that
$N=2N_xN_yN_z$. Figure~\ref{fig:3D_Amoeba} provides direct spectral
evidence at the smallest dimension. Table~\ref{tab:three_dimensional_info}
summarizes the matrix, timing, and GMRES data, while
Figures~\ref{fig:3D_runtime} and~\ref{fig:3D_Amoeba_trace} show the runtime
breakdown and estimated interior counts, respectively.

\begin{table}[!htbp]
\centering
\caption{Matrix information for the three-dimensional system with
$N=2N_x^3$. LU size is the total memory for all $k_1$ inner-shift
factorizations. Offline covers all $k_1$ inner shifts; online is the
remaining runtime. The \texttt{Eig} time at $N=2{,}000$ uses double
precision; at $N=16{,}000$, it uses $70$-digit arithmetic. All times are
in seconds.}
\label{tab:three_dimensional_info}
\begin{tabular}{crrr@{\(\,\times\,\)}lr@{\(\,\times\,\)}l
    r@{\(\,\times\,\)}lr@{\(\,\times\,\)}lc}
    \toprule
    $N_x$ & $N$ & nnz & \multicolumn{2}{c}{LU size (GB)}
    & \multicolumn{2}{c}{\texttt{Eig}}
    & \multicolumn{2}{c}{Offline}
    & \multicolumn{2}{c}{Online} & GMRES \\
    \midrule
    10 & 2,000 & 18,200 & $1.36$ & $10^{0}$ & $7.62$ & $10^2$
    & $2.67$ & $10^0$ & $1.05$ & $10^1$ & 14 \\
    20 & 16,000 & 152,800 & $3.94$ & $10^{1}$ & $2.22$ & $10^5$
    & $5.04$ & $10^1$ & $1.27$ & $10^2$ & 29 \\
    25 & 31,250 & 301,250 & $1.17$ & $10^{2}$
    & \multicolumn{2}{c}{--} & $2.07$ & $10^2$
    & $1.25$ & $10^3$ & 100 \\
    32 & 65,536 & 636,928 & $4.06$ & $10^{2}$
    & \multicolumn{2}{c}{--} & $1.14$ & $10^3$
    & $4.29$ & $10^3$ & 100 \\
    \bottomrule
\end{tabular}
\end{table}

\FloatBarrier

The three-dimensional connectivity produces substantially more fill-in
than the two-dimensional examples. The largest case, $N=65{,}536$, requires
$5421.7$ seconds, and further growth is limited primarily by LU storage.
The GMRES iteration counts are $14$, $29$, $100$, and $100$. For the two
largest cases, the relative residuals are $6.5307\times10^{-13}$ and
$2.26171\times10^{-9}$, respectively. The latter run reaches the iteration
limit. Its positive count estimate is therefore exploratory, not a
converged eigenvalue count. No buffer-zone guarantee is claimed.

Direct eigendecomposition detects $64$ eigenvalues inside the unit disk at
$N=2{,}000$ with 16-digit arithmetic. At $N=16{,}000$, direct
eigendecomposition detects $272$ eigenvalues inside the unit disk with
$70$-digit arithmetic from the \emph{Multiprecision Computing
Toolbox}~\cite{advanpix} and cost approximately three days. In contrast,
the proposed method produces a positive count estimate in double precision
in about $177$ seconds at $N=16{,}000$ and extends the computation to
$N=31{,}250$ and $N=65{,}536$ without computing the full spectrum.
Figure~\ref{fig:3D_Amoeba_trace} shows positive estimated interior counts
from all four methods at the tested dimensions. The estimates differ, and
some happen to be close to integers. Such proximity is an observation, not
evidence that one method is more accurate than another. Without reported
exact counts or variance information, these data do not justify selecting
MS-CR(CCC) as the most reliable estimator for this spectral-hole test.

For the cubic lattice, $N=2N_x^3$. Interior counts scaling as $N^{1/3}$,
$N^{2/3}$, or $N$ would be consistent with edge-, surface-, or bulk-scale
contributions, respectively. The four estimates in
Figure~\ref{fig:3D_Amoeba_trace} do not establish any of these laws: the
growth is irregular, and the largest run does not meet the prescribed
GMRES tolerance. The Amoeba formulation predicts zero bulk density of
states inside the proposed spectral hole~\cite{Amoeba}; it does not rule
out finite-size eigenvalues there. An asymptotically extensive interior
count would therefore challenge that prediction, but the present results
cannot distinguish such a contribution from finite-size or numerical
effects. Converged counts over a broader range of system sizes are needed
to determine whether the interior count remains extensive or becomes
subextensive in the thermodynamic limit.

\section{Conclusions}\label{sec:conclusion}

We have developed a scalable framework for testing spectral bounds of
large non-Hermitian matrices. The framework reformulates the enclosure
question as an indicator-function trace problem and evaluates the resulting
eigenvalue count through rational filtering and randomized trace
estimation. Its error analysis separates the effects of inexact shifted
solves, stochastic sampling, and rational approximation. This separation
clarifies which computational diagnostics are required, although the
present implementation does not yet combine them into a fully computable
total-error certificate.

The CCC algorithm couples two complementary ideas. First, the composite
contour construction extends the circular rule to simply or multiply
connected regions with piecewise smooth boundaries. It sharpens the scalar
filter through an outer degree $k_2$ while requiring sparse factorizations
only for the $k_1$ inner contour shifts; the outer shifted systems reuse a
common Krylov basis in multi-shift GMRES. Second, the corrected estimator
samples the approximate exterior projector rather than the interior
projector. This correction reduces the sampling variance when the proposed
enclosure is valid and the complementary matrix function has small norm.
The numerical approximation tests show that the composite filter can reach
near-machine precision and substantially outperform direct trapezoidal
discretization at matched nominal degree.

The large-scale experiments demonstrate both the capability and the
limitations of the framework. For the reciprocal system, the results are
consistent with the coincident PBC and Amoeba bounds through
$N=1{,}250{,}000$, with the largest computation completed in $1491$
seconds. For the non-reciprocal system, the PBC results remain consistent
with the proposed bound through $N=785{,}347$ in $2045.8$ seconds, whereas
the tighter Amoeba contour becomes precision sensitive beyond
$N=31{,}415$ because of severe pseudospectral amplification near the
shifted systems. In the three-dimensional problem, the method detects in
double precision the finite-size violation of the predicted unit-disk
spectral hole: the $N=16{,}000$ case takes about $177$ seconds, compared
with approximately three days for a $70$-digit direct eigendecomposition.
Trace estimates are also obtained up to $N=65{,}536$, but the largest run
reaches the GMRES iteration limit.

Several issues remain open. A practical certification procedure would
evaluate a total error bound at a prescribed confidence level and use the
integer-count criterion in Section~\ref{sec:error_decomposition} to
conclude that the exact exterior count is zero. Such a bound must combine
rational-approximation, sampling, and linear-solver errors, including
their amplification for highly nonnormal matrices. This remains beyond
the diagnostics available in the current implementation.
The complete composite approximation on general, possibly
nonsmooth regions also requires further theory, especially for selecting
and coupling $k_1$ and $k_2$ and for controlling the effective pole
locations. Selective high-precision solves and explicit condition
diagnostics may extend the accessible Amoeba calculations, while
memory-aware factorizations and improved Krylov solvers are needed for
larger three-dimensional systems. Finally, using the computed counts to
infer an unknown spectral boundary, rather than only testing a prescribed
one, is a natural extension of the present framework.






\printcredits

\bibliographystyle{elsarticle-num-names}

\bibliography{main}



\end{document}